\documentclass[11pt,reqno]{amsart}

\usepackage{amsmath,amsthm,amsfonts,amssymb,amscd,mathtools,bm}
\usepackage{xcolor}
\usepackage[unicode=true,hidelinks]{hyperref}
\usepackage[shortlabels]{enumitem}
\usepackage[T1]{fontenc}
\usepackage{empheq}
\usepackage{placeins}
\usepackage{float}

\usepackage{tikz} 
\usepackage{graphicx}  
\usepackage{subcaption, wrapfig}

\theoremstyle{plain}
\newtheorem{theorem}{Theorem}[section]
\newtheorem{lemma}[theorem]{Lemma}
\newtheorem{corollary}[theorem]{Corollary}
\newtheorem{proposition}[theorem]{Proposition}

\theoremstyle{definition}

\theoremstyle{remark}

\numberwithin{equation}{section}
\allowdisplaybreaks

\newcommand{\rd}{\mathrm{d}}

\newcommand{\dy}{\mathrm{d}y}

\newcommand{\dt}{\mathrm{d}t}
\newcommand{\N}{\mathbb N}
\newcommand{\Z}{\mathbb Z}
\newcommand{\Q}{\mathbb Q}
\newcommand{\R}{\mathbb R}
\newcommand{\C}{\mathbb C}
\newcommand{\eps}{\varepsilon}
\DeclareMathOperator{\supp}{supp}

\newcommand{\T}{\mathbb T}

\newcommand{\cS}{\mathcal S}
\newcommand{\cC}{\mathcal C}
\newcommand{\cL}{\mathcal L}
\newcommand{\cB}{\mathcal B}

\newcommand{\cF}{\mathcal F}

\title[]{The full boundedness range of the \\ bilinear maximal function}

\author[]{Nuno J. Alves}
\author[]{Loukas Grafakos}

\address[N.~J.~Alves]{
CEMSE Division, King Abdullah University of Science and Technology (KAUST),
Thuwal 23955-6900, Saudi Arabia.}
\email{nuno.januarioalves@kaust.edu.sa}

\address[L.~Grafakos]{
Department of Mathematics, University of Missouri, Columbia MO 65211, USA.}
\email{grafakosl@umsystem.edu}

\begin{document}

\begin{abstract}
We establish the full range of strong-type bounds for the bilinear 
maximal operator
\[
M(f_1,f_2)(x)=\sup_{r>0}\frac{1}{2r}
\int_{-r}^{r}|f_1(x-y) \,f_2(x+y)|\,\dy.
\]
More precisely, we prove that $M$ maps $L^{p_1}(\R)\times L^{p_2}(\R)$ boundedly into $L^p(\R)$ whenever $1<p_1,p_2\leq\infty$ and $1/p=1/p_1+1/p_2$, thereby extending the previously known range $p>2/3$ to 
the full open range $p>1/2$.  The key ingredient of the proof is a distributional estimate  at the critical exponent $(1,1,1/2)$, with a logarithmic loss, for the discrete analogue of~$M$ on~$\Z$. This is obtained by combining methods from Fourier analysis and additive combinatorics. The continuous strong-type bounds are subsequently deduced via transference and interpolation. We also establish the failure of restricted weak-type estimates when either $p_1$ or $p_2$ equals $1$ and the other is finite.
\end{abstract}

\maketitle
\thispagestyle{empty}

\section{Introduction and main results}\label{sec:introduction}
Let $M$ be the bilinear maximal operator, defined for measurable functions $f_1,f_2$ on $\R$ by
\begin{equation}\label{eq:BMF}
 M(f_1,f_2)(x):=\sup_{r>0}\frac{1}{2r}
 \int_{-r}^{r}|f_1(x-y)\,f_2(x+y)|\,\dy.
\end{equation}
This operator is closely related to the study of pointwise convergence of bilinear ergodic averages
(see Bourgain~\cite{Bourgain}). Using the time-frequency methods developed in his joint work with Thiele on the bilinear Hilbert transform~\cite{LT1,LT2}, Lacey~\cite{Lacey}
proved that $M$ is bounded from
$L^{p_1}(\R)\times L^{p_2}(\R)$ into $L^p(\R)$ whenever
$1<p_1,p_2<\infty$, $1/p=1/p_1+1/p_2$, and $2/3<p\le1$.
These bounds were subsequently recovered and generalized to the multilinear setting by
Demeter, Tao, and Thiele~\cite{DTT}. For $p>1$, the estimate follows from H\"older's inequality and the classical bounds for the Hardy--Littlewood maximal operator.

We settle the remaining open range $1/2<p\le2/3$, thereby establishing boundedness for all $1<p_1,p_2\le\infty$.

\begin{theorem}\label{thm:M_strong_bounds}
Let $1<p_1,p_2\le\infty$ and $1/p=1/p_1+1/p_2$.
Then there exists a positive constant $C$, depending
only on $p_1$ and $p_2$, such that
\begin{equation}\label{eq:real-strong}
 \big\|M(f_1,f_2)\big\|_{L^p(\R)}
 \le C\, \|f_1\|_{L^{p_1}(\R)} \, \|f_2\|_{L^{p_2}(\R)},
\end{equation}
for all $f_i\in L^{p_i}(\R)$, $i=1,2$.
\end{theorem}

We also determine the restricted weak-type behavior of $M$ when $p_1=1$ or $p_2=1$.

\begin{theorem}\label{thm:mixed_endpoints}
For every $1\le q<\infty$, the bilinear maximal operator $M$
fails to be of restricted weak types $(1,q,q/(q+1))$
and $(q,1,q/(q+1))$.
\end{theorem}

In other words, for each $1\le q<\infty$, there is no
positive constant $C_q$ such that
\[
 \lambda\big|\big\{x\in\R:\, M(\chi_A,\chi_B)(x)>\lambda\big\}\big|^{1+1/q}
 \le C_q|A||B|^{1/q}
\]
for all $\lambda>0$ and all measurable sets
$A,B\subseteq\R$ of finite measure, and likewise with
$A$ and $B$ interchanged on the right-hand side.
Here, $\chi_A$ denotes the characteristic function of $A$,
and $|A|$ denotes its Lebesgue measure.

In contrast, by the classical bounds for the Hardy--Littlewood maximal operator, $M$ is of weak types $(1,\infty,1)$ and $(\infty,1,1)$, but not of the corresponding strong types, as can be seen by taking one of the input functions to be identically one.
Thus the range of exponents in Theorem~\ref{thm:M_strong_bounds} is optimal within $1\le p_1,p_2\le\infty$.

\begin{figure}[H]
\centering

\tikzset{
  point/.style={fill=white, draw, circle,
                inner sep=1.4pt, line width=0.8pt},
  pointsm/.style={circle, fill=black, inner sep=0.55pt}
}

\begin{tikzpicture}[scale=0.6, every node/.style={font=\small}]

  \coordinate (T) at (0,3);
  \coordinate (L) at (-3,0);
  \coordinate (R) at (3,0);
  \coordinate (B) at (0,-3);

  \draw[thick, dash pattern=on 3pt off 1.9pt,
      dash phase=0.9pt] (T)--(L);
  \draw[thick, dash pattern=on 3pt off 1.9pt,
      dash phase=0.9pt] (T)--(R);
  \draw[thick] (L)--(B)--(R);

  \path (T) node[point]{};
  \path (L) node[point]{} node[pointsm]{};
  \path (R) node[point]{} node[pointsm]{};
  \path (B) node[point,fill=black]{};

  \node[above=4pt] at (T) {$(1,1,2)$};
  \node[left=4pt] at (L) {$(1,0,1)$};
  \node[right=4pt] at (R) {$(0,1,1)$};
  \node[below=4pt] at (B) {$(0,0,0)$};

  \node[rotate=45,above=3pt] at (-1.5,1.5) {RWT fails};
  \node[rotate=-45,above=3pt] at (1.5,1.5) {RWT fails};
  \node[rotate=-45,below=3pt] at (-1.5,-1.5) {ST holds};
  \node[rotate=45,below=3pt] at (1.5,-1.5) {ST holds};

\node at (0,0) {ST holds};

\end{tikzpicture}

\caption{Boundedness of $M$ in reciprocal-exponent coordinates $(1/p_1,1/p_2,1/p)$. Strong type (ST) holds in the interior and along the solid edges, while restricted weak type (RWT) fails along the dashed edges. At the vertices, black denotes strong type, a black center denotes weak type only, and white denotes failure of restricted weak type.}
\label{fig:boundary}
\end{figure}
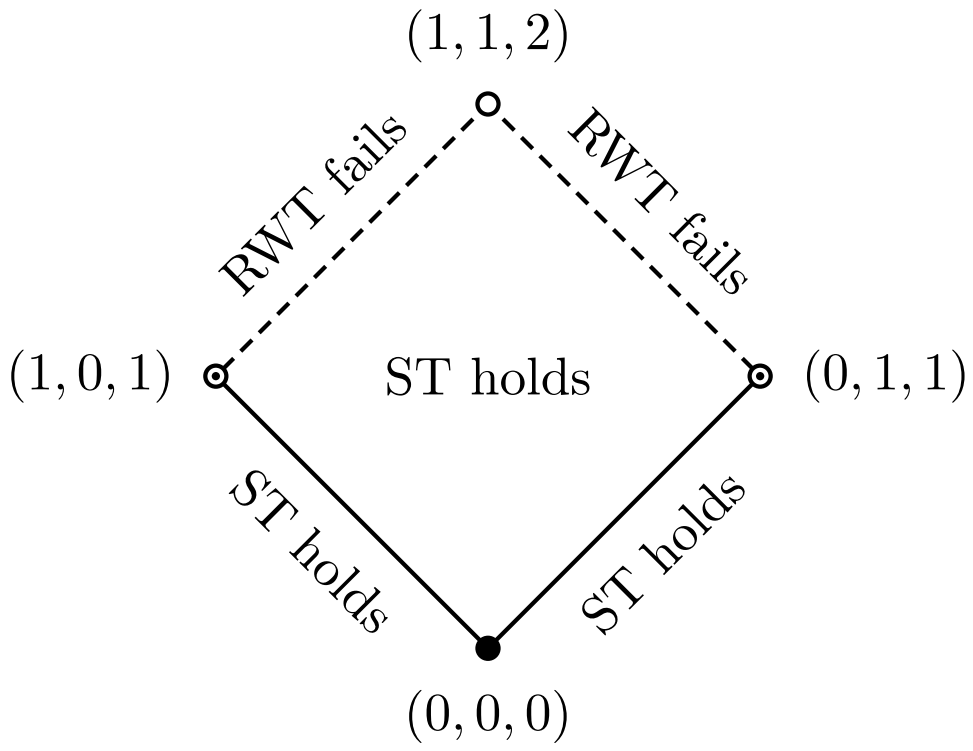

In view of the preceding weak-type bounds and the strong type $(\infty,\infty,\infty)$, multilinear interpolation (see~\cite{GK,GrafakosModern}) reduces the proof of
Theorem~\ref{thm:M_strong_bounds} to establishing that $M$ is of restricted weak type $(2p,2p,p)$ for every $p>1/2$. More precisely, we shall prove that for every $p>1/2$ there exists a positive constant $C_p$, depending only on $p$, such that
\begin{equation}\label{eq:M_RWT_p}
 \lambda^p\big|\{x\in\R:
 M(\chi_A,\chi_B)(x)>\lambda\}\big|
 \le C_p\sqrt{|A||B|}
\end{equation}
for all $\lambda>0$ and all measurable sets $A,B\subseteq\R$ of finite measure.

To prove \eqref{eq:M_RWT_p}, we establish a
distributional estimate for the discrete bilinear maximal operator $M_\Z$ defined for functions $f_1,f_2$ on $\Z$ by
\begin{equation}\label{eq:BMFZ}
 M_\Z(f_1,f_2)(x)
 :=\sup_{R\in\N_0}\frac{1}{2R+1}
 \sum_{k=-R}^{R}|f_1(x-k)\,f_2(x+k)|,
\end{equation}
where $\N_0:=\N\cup\{0\}$. Given two finite sets
$P,Q\subseteq\Z$ and $0<\lambda\le1$, we set
\begin{equation}\label{eq:E_lambda_Z}
 E_\lambda^\Z(P,Q)
 :=\Big\{x\in\Z:\, M_\Z(\chi_P,\chi_Q)(x)>\lambda\Big\}.
\end{equation}
For subsets of $\Z$, the notation $|\cdot|$ denotes cardinality.

Our result for $M_\Z$ is the following.

\begin{theorem}\label{thm:MZ_log}
There exists a positive absolute constant $C$ such that
\begin{equation}\label{eq:MZ_log}
 \big|E_\lambda^\Z(P,Q)\big|
 \le C\lambda^{-1/2}\left(\log\frac2\lambda\right)^{23}
                 \sqrt{|P||Q|}
\end{equation}
for all finite sets $P,Q\subseteq\Z$ and $0<\lambda\le1$.
\end{theorem}

For each $\eps>0$, the function
$\lambda^\eps(\log(2/\lambda))^{23}$ is bounded on $(0,1]$.
Thus Theorem~\ref{thm:MZ_log} implies that
\begin{equation}\label{eq:MZ_RWT_eps}
 \big|E_\lambda^\Z(P,Q)\big|
 \le C_\eps\,\lambda^{-1/2-\eps}\sqrt{|P||Q|}
\end{equation}
for all finite sets $P,Q\subseteq\Z$ and $0<\lambda\le1$,
where $C_\eps$ depends only on $\eps$. 

The equivalence of estimates \eqref{eq:M_RWT_p} and
\eqref{eq:MZ_RWT_eps} for $p=1/2+\eps$ follows by the same
arguments as in the proof of~\cite[Proposition~14.1]{DTT}.
Thus Theorem~\ref{thm:M_strong_bounds} follows from
Theorem~\ref{thm:MZ_log}, whose proof is given in
Sections~\ref{sec:strategy}--\ref{sec:distribution}.
Theorem~\ref{thm:mixed_endpoints} is proved in
Section~\ref{sec:endpoints}.

In Section~\ref{sec:applications} we discuss several consequences of our results in ergodic theory, number theory, and analysis. In particular, the logarithmic estimate in Theorem~\ref{thm:MZ_log}
yields convergence results for ergodic averages beyond the scale of Lebesgue spaces $L^q$, $q>1$, as well as quantitative bounds for the number of centers of arithmetic progressions.

\section{Strategy for the strong bounds} \label{sec:strategy}

We first make some elementary reductions. Let $P,Q\subseteq\Z$
be finite, $0<\lambda\le1$, and set $E:=E_\lambda^\Z(P,Q)$.
The centered Hardy--Littlewood maximal operator on $\Z$,
defined by
\[
 M_\Z^{\rm HL}f(x):=\sup_{R\in\N_0}
 \frac{1}{2R+1}\sum_{k=-R}^R |f(x+k)|,
 \qquad x\in\Z,
\]
satisfies the classical weak type $(1,1)$ estimate
\begin{equation}\label{eq:scalar-maximal}
 \big|\big\{x\in\Z:\,M_\Z^{\rm HL}f(x)>t\big\}\big|
 \le\frac{3}{t}\sum_{y\in\Z}|f(y)|,
 \qquad t>0,
\end{equation}
for $f\in\ell^1(\Z)$. Since
\[
 M_\Z(\chi_P,\chi_Q)\le
 \min\big\{M_\Z^{\rm HL}\chi_P,M_\Z^{\rm HL}\chi_Q\big\},
\]
it follows from \eqref{eq:scalar-maximal} that
\begin{equation}\label{eq:cardinality}
 \lambda|E|\le3\min\{|P|,|Q|\}.
\end{equation}

Theorem~\ref{thm:MZ_log} is immediate if $E$ is empty,
and by symmetry we may assume that $|P|\le|Q|$.
If $|Q|\ge|E|$, then
\[
 \lambda|E|^2\le3|P||E|\le3|P||Q|,
\]
which implies \eqref{eq:MZ_log}. It therefore suffices to
consider
\begin{equation}\label{eq:working-range}
 0<\frac{\lambda}{3}|E|\le|P|\le|Q|<|E|.
\end{equation}
Moreover, \eqref{eq:cardinality} gives
\[
 |E|\le3\lambda^{-1}\sqrt{|P||Q|}.
\]
Thus, for any fixed $\lambda_0\in(0,1)$, the estimate~\eqref{eq:MZ_log} holds for $\lambda_0\le\lambda\le1$
with a constant depending only on $\lambda_0$. We may therefore assume throughout the proof that $\lambda$ is sufficiently small.

\smallskip

Our approach is substantially different from the time-frequency
method in~\cite{Lacey}. The proof is based on estimates for
localized convolutions, which we now introduce. Given a
finite interval $I$ in $\Z$ and a finite set $F\subseteq\Z$, let
\begin{equation}\label{eq:Gamma}
 \Gamma^I_{F,Q}(x):=
 \frac{1}{|I|}(\chi_F*\chi_{Q\cap I})(2x),
 \qquad x\in\Z.
\end{equation}
When $I$ is centered at $x$, the quantity
$\Gamma^I_{P\cap I,Q}(x)$ is precisely the corresponding
average in \eqref{eq:BMFZ}.

The idea is to find a set $W\subseteq E$ whose cardinality
is comparable to that of $E$ and, for each $x\in W$, an
interval $I(x)$ containing $x$ such that the sum
\[
 \mathcal I=
 \sum_{x\in W}\Gamma^{I(x)}_{P\cap I(x),Q}(x)
\]
satisfies
\begin{equation}\label{eq:strategy-bounds}
 c\lambda|E|\le\mathcal I
 \le C\left(\log\frac{2}{\lambda}\right)^{46}
 \frac{|P||Q|}{|E|}+C\lambda^2|E|.
\end{equation}
For $\lambda$ sufficiently small, we absorb the last term
into the left-hand side and obtain \eqref{eq:MZ_log} by
multiplying by $|E|/\lambda$ and taking square roots.

The first part of the proof concerns the choice of the
intervals $I(x)$. We consider the triadic subintervals of
a sufficiently large interval of integers containing $P$
and $Q$. On each subinterval we approximate a linear combination of
$\chi_P$ and $\chi_Q$ by a trigonometric polynomial. Except
on the initial interval, we start with the polynomial already
obtained on the smallest triadic interval strictly containing
the given subinterval. By estimating the coefficients
of these polynomials and studying the distribution of their
frequencies, we can compare convolutions on nested intervals.
This allows us to select a family $\mathcal S$ of intervals
satisfying
\[
 \sum_{I\in\mathcal S}|I|\le C\lambda^{-11}|E|
\]
and
\[
 \frac{|Q\cap I|}{|I|}\le C\frac{|Q|}{|E|},
 \qquad I\in\mathcal S,
\]
such that, for each $x$ in a fixed proportion of $E$,
there is an interval $I\in\mathcal S$ containing $x$ for
which $\Gamma^I_{P\cap I,Q}(x)\ge c\lambda$.

For the upper bound in \eqref{eq:strategy-bounds}, we
would like to make use of the product
\[
 \frac{|P||Q|}{|E|}
 =|E|\,\frac{|P|}{|E|}\,\frac{|Q|}{|E|}.
\]
While the selection of intervals gives control of the
density of $Q$, we need a different argument for $P$.
To this end, we use ideas from additive combinatorics.
We consider sets $T$ containing a large subset $X$ such
that adding several copies of $X-X$ to $T$ at most
doubles its cardinality. Using the common-translates
argument of Kelley and Meka (see~\cite{KM,BS}) and a
construction of approximate periods, we estimate
localized convolutions in terms of the density of their
first input on sets of this form. A maximal estimate
for each fixed $T$ then allows us to combine these
estimates with the density bounds for $Q$.

Finally, we decompose $P$ using families of such sets
at successive densities. The quantitative control of
the subsets $X$ as the density increases gives rise
to the logarithmic factor in \eqref{eq:strategy-bounds},
while the bound for the total length of the selected
intervals allows us to control the sum of the errors.

\section{Preliminaries}\label{sec:prelim}

Throughout the proof, $c$ and $C$ denote positive absolute constants that may change from line to line. Unless otherwise indicated, all logarithms are natural. By an interval of length $L$ in $\Z$ we mean a set of $L$ consecutive integers.
Given $A,B\subseteq\Z$, we write
$A+B=\big\{a+b:\, a\in A,\ b\in B\big\}$ and define $A-B$ similarly. For finitely supported functions $f,g$ on $\Z$, their convolution is defined by
\[
 (f*g)(x):=\sum_{y\in\Z} f(y) \, g(x-y),\qquad x\in\Z.
\]

\subsection{Triadic intervals and localized convolutions}

Given $R\in\N_0$ and $x\in\Z$, put
$I_x=\{x+k:|k|\le R\}$. Since $y\in I_x$ if and only
if $2x-y\in I_x$, the change of variable $y=x-k$ gives
\[
 \frac{1}{2R+1}\sum_{k=-R}^R\chi_P(x-k)\chi_Q(x+k)
 =\frac{1}{|I_x|}(\chi_{P\cap I_x}*\chi_{Q\cap I_x})(2x).
\]
We wish to replace the intervals $I_x$ by triadic
subintervals of a single interval $J$. This will allow
us to compare averages over intervals of different lengths
containing the same point.

Let the length of $J$ be a power of three. Starting with
$J$, we divide each interval of length greater than one
into three consecutive intervals of equal length. We
continue in this way until we reach the singletons. We denote the family of all the
intervals so obtained, including $J$, by $\mathcal D$.
Two intervals in $\mathcal D$ are either disjoint or one
contains the other. For each $I\in\mathcal D$, write
$I^\circ$ for its middle third, with the convention that
$I^\circ=I$ when $|I|=1$.

For finite sets $F,Q\subseteq\Z$, the \emph{localized convolution}
introduced in \eqref{eq:Gamma} can be written as
\begin{equation}\label{eq:local-convolution}
 \Gamma^I_{F,Q}(x)
 =\frac1{|I|}\sum_{z\in Q\cap I}\chi_F(2x-z),
 \qquad x\in\Z.
\end{equation}
Initially we shall take $F=P\cap I$. In estimating the
convolution from above we shall need to enlarge the first
set, keeping the second set fixed. This is why only the
second set is intersected with $I$ in \eqref{eq:local-convolution}.

\begin{lemma}\label{lem:prelim_localized}
Let $P,Q\subseteq\Z$ be finite, $0<\lambda<1$ and
$E=E_\lambda^\Z(P,Q)$. There exists an interval $J$
containing $P\cup Q\cup E$, of length a power of three,
such that its family $\mathcal D$ of triadic subintervals
satisfies
\begin{equation}\label{eq:prelim_localized}
 \left|\bigcup_{I\in\mathcal D}
 \{x\in E\cap I^\circ:\Gamma^I_{P\cap I,Q}(x)>\lambda/5\}\right|
 \ge\frac{|E|}{3}.
\end{equation}
\end{lemma}

\begin{proof}
Choose an interval $\{a,\ldots,a+D-1\}$ containing
$P\cup Q$. If $x-k\in P$ and $x+k\in Q$, then $x$
belongs to this interval and $2|k|\le D-1$. Thus the
interval also contains $E$ and in \eqref{eq:BMFZ} we
need only consider $R\le(D-1)/2$, since increasing the
radius beyond $\lfloor(D-1)/2\rfloor$ adds only zeros
to the sum.

Let $H$ be a power of three with $H\ge2D$. For each
$s=0,\ldots,H-1$, consider the interval
\[
 J_s=\{a-s,\ldots,a-s+3H-1\}.
\]
Each of these intervals contains $\{a,\ldots,a+D-1\}$.
For $x\in E$ fix a radius $R\le(D-1)/2$ at which the
average in \eqref{eq:BMFZ} exceeds $\lambda$. Take $L$
to be the smallest power of three greater than or equal
to $3R+1$. As $3R+1\le H$, we have $L\le H$, and hence
$L$ divides $H$. Moreover,
\[
 2R+1\le L<3(3R+1)\le5(2R+1).
\]
Let $I$ be the triadic subinterval of $J_s$ of length $L$
containing $x$. If $x\in I^\circ$, we have $x\pm k\in I$
for every $|k|\le R$. Indeed, when $L>1$, there are at
least $L/3$ points of $I$ on either side of $x$ and
$R\le L/3$, whereas for $L=1$ we have $R=0$. Consequently,
\[
 \Gamma^I_{P\cap I,Q}(x)
 \ge\frac1L\sum_{k=-R}^R\chi_P(x-k)\chi_Q(x+k)
 >\frac{\lambda}{5}.
\]

The length $L$ depends on $x$ but was chosen independently
of $s$. As $s$ ranges from $0$ to $H-1$, the position of
$x$ in its interval of length $L$ takes each of the $L$
possible values exactly $H/L$ times. Thus $x\in I^\circ$
for at least $H/3$ choices of $s$. Summing over $x\in E$
and averaging over $s$ gives \eqref{eq:prelim_localized}
for some $J=J_s$.
\end{proof}

The restriction to $I^\circ$ serves a second purpose.
When $x$ is close to an endpoint of $I$, there may be very
few pairs $(y,z)\in I\times I$ with $y+z=2x$. The number of
these pairs is the cardinality of the interval
\[
 D_I(x):=I\cap(2x-I),\qquad x\in I.
\]
If $x$ is the $(k+1)$st point of $I$, then
\[
 D_I(x)=\{x+h: |h|\le\min\{k,|I|-1-k\}\}.
\]
In particular, for all $I\in\mathcal D$, including $J$
and the singletons,
\begin{equation}\label{eq:central-size}
 \tfrac23|I|\le |D_I(x)|\le |I|\qquad(x\in I^\circ).
\end{equation}

We also record how far the first variable in
\eqref{eq:local-convolution} can lie from $I$ when we
enlarge $P\cap I$. For $I=\big\{y+k:\, |k|\le R, \ k \in \Z\big\}$, we write
$3I:=\big\{y+k:\,|k|\le3R, \ k \in \Z\big\}$. We have
\begin{equation}\label{eq:triple-interval}
 2x-z\in3I\ (x,z\in I),\quad
 I+\{h:|h|\le |I|/3\}\subseteq3I,\quad
 |3I|\le3|I|.
\end{equation}
The first assertion follows from $|2x-z-y|\le3R$.
For the second, $|I|/3\le2R$ when $R\ge1$, and the only
permitted shift when $R=0$ is zero. Moreover, for $x\in I$,
the interval $3I$ is contained in the interval centered
at $x$ of radius $4R$, whose cardinality is at most $4|I|$.
Thus for a nonnegative function $f\in\ell^1(\Z)$,
\begin{equation}\label{eq:triple-maximal}
 \frac1{|I|}\sum_{y\in3I}f(y)\le4M_\Z^{\rm HL}f(x),
 \qquad x\in I.
\end{equation}

\subsection{The Fourier transform on \texorpdfstring{$\Z$}{Z}}

We equip the torus $\T=\R/\Z$ with normalized Lebesgue
measure and write $\|\xi\|_{\T}$ for the distance of $\xi$
to zero in $\T$. For $x\in\Z$ and $\xi\in\T$, set
$e_\xi(x):=\exp(2\pi i x\xi)$. Given a finitely supported
function $f$ on $\Z$, its Fourier transform is defined by
\[
 \widehat f(\xi):=\sum_{x\in\Z} f(x)\overline{e_\xi(x)},
 \qquad \xi\in\T.
\]
We shall use Parseval's identity
\[
 \sum_{x\in\Z}|f(x)|^2=\int_\T|\widehat f(\xi)|^2\,\rd\xi,
\]
as well as the identity $\widehat{f*g}=\widehat f\,\widehat g$.

The characters need not be orthogonal on an interval.
For any interval $D$ and any $\xi\ne0$ in $\T$, summing
a geometric series yields
\begin{equation}\label{eq:interval-character}
 \left|\frac1{|D|}\sum_{y\in D}e_\xi(y)\right|
 \le\frac{2}{|D||1-e_\xi(1)|}
 \le\frac{1}{2|D|\|\xi\|_{\T}}.
\end{equation}
Here we used $|1-e_\xi(1)|=2\sin(\pi\|\xi\|_{\T})
\ge4\|\xi\|_{\T}$. On the other hand, when $\|\xi\|_{\T}$
is small in comparison with $1/|I|$, we shall use
\begin{equation}\label{eq:slow-character}
 |e_\xi(y-x)-1|\le2\pi\|\xi\|_{\T}|I|,\qquad x,y\in I.
\end{equation}

\subsection{Sums of sets}\label{sec:sumsets}

In Sections~\ref{sec:local-domination} and~\ref{sec:fixed-translate}
we shall need to enlarge a set $T$ by adding to it certain
differences of elements of $T$. For a positive integer $k$,
write
\[
 kA:=\{a_1+\cdots+a_k:a_1,\ldots,a_k\in A\}.
\]
We put $0A=\{0\}$. To distinguish sums of sets from
multiplication by an integer, we write
$k\cdot A=\{ka:a\in A\}$. In particular, $k\cdot A\subseteq kA$.
An exception to this convention is $3I$, which denotes
the interval with the same center as $I$ and three times
its radius, as in \eqref{eq:triple-interval}.

Let $R\ge1$ and let $m\ge2$ and $L\ge1$ be integers.
Denote by $\mathcal T(R,m,L)$ the family of sets $T\subseteq\Z$
contained in an interval of length $L$ for which there exists
a subset $X\subseteq T$ satisfying
\begin{equation}\label{eq:sumset-conditions}
 |X|\ge\exp(-R)L,\qquad |T+m(X-X)|\le2|T|.
\end{equation}
The containing interval need not belong to $\mathcal D$.
In particular, $\mathcal T(R,m,L)$ is closed under translation.
Given such a choice of $X$ and an integer $1\le d<m$, put
\begin{equation}\label{eq:enlargements}
 T^+:=T+d(X-X),\qquad T^{++}:=T^++(X-X).
\end{equation}
Since $0\in X-X$, we have
\[
 T\subseteq T^+\subseteq T^{++}\subseteq T+m(X-X),
 \qquad |T^{++}|\le2|T|.
\]

The first condition in \eqref{eq:sumset-conditions} gives
a lower bound for the number of $v\in\Z$ for which a given
point belongs to $v+X$. We shall use it in the maximal
estimate, where we pass from $T^+$ to $T^{++}$ by adding
one more difference. In the local convolution estimate
we pass from $T$ to $T^+$. Here we shall need to add many
differences, since we wish to construct sets satisfying
\eqref{eq:sumset-conditions} in turn, with a smaller value
of $m$. At the first density the set $T$ will be an interval,
for which we are free to take $m$ large by choosing $X$
to be a short subinterval. The integer $d$ will be
specified in the local convolution estimate.

\section{Selection of intervals}\label{sec:fourier-selection}

By Lemma~\ref{lem:prelim_localized}, we can use the triadic
subintervals of a single interval $J$ to obtain a lower bound for the localized convolution on a fixed proportion of the
level set. At each subdivision the sum of the lengths of
the intervals is $|J|$. We wish to obtain a similar lower
bound using a family whose total length is controlled only in terms of $\lambda$ and $|E|$.

\begin{proposition}\label{prop:selection}
Let $0<\lambda<1$, let $P,Q$ be finite subsets of $\Z$
and set $E=E_\lambda^\Z(P,Q)$.
Suppose that
\begin{equation}\label{eq:selection-assumptions}
 0<\frac{\lambda}{3}|E|\le|P|\le|Q|\le|E|.
\end{equation}
Let $J$ be an interval containing $P\cup Q$, with $|J|$
a power of three, and suppose that the family $\mathcal D$
of its triadic subintervals satisfies
\eqref{eq:prelim_localized}.
There exist absolute constants $c_1,C>0$ and a family
$\cS\subseteq\mathcal D$ such that
\begin{equation}\label{eq:selection-weight}
 \sum_{I\in\cS}|I|\le C\lambda^{-11}|E|
\end{equation}
and
\begin{equation}\label{eq:selection-density}
 \frac{|Q\cap I|}{|I|}\le100\,\frac{|Q|}{|E|},\qquad I\in\cS.
\end{equation}
Moreover, the set
\begin{equation}\label{eq:selection-level-set}
 W_0:=\bigcup_{I\in\cS}
 \big\{x\in E\cap I^\circ:\Gamma^I_{P\cap I,Q}(x)\ge c_1\lambda\big\}
\end{equation}
has cardinality at least $|E|/4$.
\end{proposition}

Throughout this section, $P,Q,E,J$ and $\mathcal D$ satisfy
the hypotheses of Proposition~\ref{prop:selection}. In
particular, $E\subseteq J$, since each point of $E$ is
the midpoint of two points of $J$.

Let us first explain how we shall reduce the number of
intervals under consideration. For $f:\Z\to\C$ and
$x\in I^\circ$, set
\[
 H_I(f)(x):=\frac1{|D_I(x)|}\sum_{y\in D_I(x)}f(y)f(2x-y),
 \qquad D_I(x)=I\cap(2x-I).
\]
We use the cardinality of $D_I(x)$ in the denominator
so that for each character $e_\theta$ we have
$H_I(e_\theta)(x)=e_\theta(2x)$, independently of $I$.
This will be useful when we compare the averages of
trigonometric polynomials over different intervals.

The map $y\mapsto 2x-y$ permutes $D_I(x)$. Thus the two
mixed terms in the expansion of $H_I(\chi_P+i\chi_Q)$
give equal sums. Setting
\[
 u:=\frac{\chi_P+i\chi_Q}{\sqrt2},
\]
we obtain
\begin{equation}\label{eq:selection-normalization}
 \Gamma^I_{P\cap I,Q}(x)=
 \frac{|D_I(x)|}{|I|}\operatorname{Im}H_I(u)(x),
 \qquad x\in I^\circ.
\end{equation}
By \eqref{eq:central-size}, the factor multiplying the
imaginary part lies between $2/3$ and $1$. For a family
$\mathcal A\subseteq\mathcal D$, write
\[
 V_{\mathcal A}(x):=
 \max_{\substack{I\in\mathcal A\\x\in I^\circ}}
 \operatorname{Im}H_I(u)(x),
\]
where the maximum over an empty family is taken to be zero.
By \eqref{eq:selection-normalization} and the fact that
$|u|\le1$, we have $0\le V_{\mathcal A}\le1$.

Given $\mathcal A$, we shall consider its intervals in
decreasing order of length and retain an interval if it
increases the maximum by more than a prescribed amount
at some point of $E$ outside a small exceptional set.
If the middle thirds of several retained intervals have
a point in common, they are nested. Thus, for any two
consecutive intervals, the difference between their
averages must exceed this amount at some point of the
smaller middle third.
The points where this happens may be different for
different pairs of intervals.

To bound the number of such intervals, we shall approximate
$u$ on each of them by a trigonometric polynomial. We
shall see that a large difference between two averages
can be accounted for by certain terms of the polynomials
and that each term can occur in only a limited number
of these comparisons.

\subsection{Approximation by trigonometric polynomials}

For $I\in\mathcal D$ put
\[
 \|f\|_I:=\left(\frac1{|I|}\sum_{y\in I}|f(y)|^2\right)^{1/2}.
\]
Fix $0<t\le1/2$. We wish to approximate $u$ on each
interval $I$ by a trigonometric polynomial $g_I$ so that
the Fourier transform of $\chi_I(u-g_I)$ is small.
To control the number of terms used in these approximations,
we take as our first approximation on each of the three
subintervals of $I$ the polynomial already obtained on $I$.

More precisely, we start with $g=0$ on $J$. For $I\ne J$,
let $\widetilde I$ be the smallest interval in $\mathcal D$
strictly containing $I$ and start with $g=g_{\widetilde I}$.
Choose $\theta\in\T$ maximizing
$|\widehat{\chi_I(u-g)}(\theta)|$. Such a choice is possible
since the Fourier transform of a finitely supported function
is continuous on the compact set $\T$. Put
\[
 a=\frac1{|I|}\sum_{y\in I}(u(y)-g(y))\overline{e_\theta(y)}.
\]
If $|a|>t^8$, we replace $g$ by $g+ae_\theta$ and
choose a maximizing frequency again. Since $|e_\theta|=1$,
\begin{equation}\label{eq:greedy-decrement}
 \|u-g-ae_\theta\|_I^2=\|u-g\|_I^2-|a|^2.
\end{equation}
Each addition decreases the squared norm by more than
$t^{16}$, and so after finitely many additions we obtain
a polynomial $g_I$ satisfying
\begin{equation}\label{eq:greedy-remainder}
 \max_{\xi\in\T}
 |\widehat{\chi_I(u-g_I)}(\xi)|\le t^8|I|.
\end{equation}
Write
\[
 g_I=\sum_{\nu\in\Lambda_I}a_\nu e_{\theta_\nu},
 \qquad B_I=\sum_{\nu\in\Lambda_I}|a_\nu|^2,
\]
where the indices in $\Lambda_I$ correspond to all the
terms added on $I$ and the intervals containing it. We
keep distinct occurrences of a term separate, even when
their frequencies agree. In particular, if $I\subseteq K$,
then $\Lambda_K\subseteq\Lambda_I$ and each term of
$g_K$ occurs unchanged in $g_I$.

We now sum the decreases in \eqref{eq:greedy-decrement}
over $\mathcal D$. Multiplying that identity by $|I|$ and
summing over the terms added on $I$, we obtain, when
$I\ne J$,
\[
 |I|(B_I-B_{\widetilde I})
 =\sum_{y\in I}|u(y)-g_{\widetilde I}(y)|^2
  -\sum_{y\in I}|u(y)-g_I(y)|^2.
\]
For $I=J$ the same identity holds if we replace
$B_{\widetilde I}$ and $g_{\widetilde I}$ by zero.
For each $K\in\mathcal D$ with $|K|>1$, the three intervals
$I$ with $\widetilde I=K$ form a partition of $K$. Thus
the terms involving $B_K$ and $|u-g_K|^2$ cancel when
we sum over $\mathcal D$, giving
\begin{equation}\label{eq:greedy-budget}
\begin{split}
 \sum_{x\in J} B_{\{x\}}
 &=\sum_{x\in J}|u(x)|^2
   -\sum_{x\in J}|u(x)-g_{\{x\}}(x)|^2\\
 &\le \frac{|P|+|Q|}{2}\le |E|,
\end{split}
\end{equation}
where we used \eqref{eq:selection-assumptions}.
It follows that, for all but at most $t^2|E|$ points
$x\in J$, we have $B_{\{x\}}\le t^{-2}$ and hence
$B_I\le t^{-2}$ for every $I\in\mathcal D$ containing $x$.

Suppose that $B_I\le t^{-2}$. Since $|a_\nu|>t^8$ for
each $\nu\in\Lambda_I$, we have
\begin{equation}\label{eq:greedy-count}
 |\Lambda_I|\le t^{-16}B_I\le t^{-18},\qquad
 \sum_{\nu\in\Lambda_I}|a_\nu|\le t^{-8}B_I\le t^{-10}.
\end{equation}
To estimate $\|g_I\|_I$ we use the fact that
\eqref{eq:greedy-remainder} holds in particular at
each of the frequencies $\theta_\nu$. Thus,
\[
 \left|\frac1{|I|}\sum_{y\in I}
        (u(y)-g_I(y))\overline{g_I(y)}\right|
 \le t^8\sum_{\nu\in\Lambda_I}|a_\nu|\le B_I.
\]
Since $|u|\le1$, the Cauchy--Schwarz inequality gives
$\|g_I\|_I^2\le\|g_I\|_I+B_I$, from which we deduce that
\begin{equation}\label{eq:greedy-norm}
 \|g_I\|_I\le 1+\sqrt{B_I}\le 2/t.
\end{equation}

We claim that, still assuming $B_I\le t^{-2}$,
\begin{equation}\label{eq:selection-chebyshev}
 \left|\{x\in I^\circ:|H_I(u)(x)-H_I(g_I)(x)|>t\}\right|
 \le Ct^{12}|I|.
\end{equation}
In fact, for any two functions $f,g$ on $\Z$, we have
\begin{equation}\label{eq:selection-difference}
 H_I(f)(x)-H_I(g)(x)
 =\frac{\big(\chi_I(f-g)*\chi_I(f+g)\big)(2x)}{|D_I(x)|},
 \qquad x\in I^\circ,
\end{equation}
by the commutativity of convolution. In particular, by
the Cauchy--Schwarz inequality and \eqref{eq:central-size},
\begin{equation}\label{eq:selection-cs}
 |H_I(f)(x)-H_I(g)(x)|
 \le\tfrac32\|f-g\|_I\|f+g\|_I.
\end{equation}
For $f=u$ and $g=g_I$ we use instead the smallness of
the Fourier transform of the remainder on $I$. Since
$x\mapsto2x$ is injective on $\Z$, by
\eqref{eq:selection-difference}, \eqref{eq:central-size}
and Parseval's identity we have
\begin{align*}
 &\sum_{x\in I^\circ}|H_I(u)(x)-H_I(g_I)(x)|^2\\
 &\quad\le\frac{C}{|I|^2}\sum_{z\in\Z}
 \big|\big(\chi_I(u-g_I)*\chi_I(u+g_I)\big)(z)\big|^2\\
 &\quad=\frac{C}{|I|^2}\int_\T
 |\widehat{\chi_I(u-g_I)}(\xi)|^2
 |\widehat{\chi_I(u+g_I)}(\xi)|^2\,\rd\xi\\
 &\quad\le Ct^{16}|I|\,\|u+g_I\|_I^2\le Ct^{14}|I|,
\end{align*}
where we used \eqref{eq:greedy-remainder}, Parseval's
identity once more and \eqref{eq:greedy-norm}. Chebyshev's
inequality now gives \eqref{eq:selection-chebyshev}. The
power $t^8$ in \eqref{eq:greedy-remainder} was chosen so
that, for a family of total length at most $Ct^{-11}|E|$,
summing \eqref{eq:selection-chebyshev} over the intervals
with $B_I\le t^{-2}$ gives a bound of $Ct|E|$.

\subsection{Comparison of averages over nested intervals}

Even when the polynomial is the same on two nested intervals,
the values of its averages may differ. To see which terms
are responsible for this difference, consider the contribution
of two characters $e_\theta,e_{\theta'}$ to the average of
a polynomial. For $x\in I^\circ$ we have
\begin{equation}\label{eq:selection-characters}
 \frac1{|D_I(x)|}\sum_{y\in D_I(x)}e_\theta(y)e_{\theta'}(2x-y)
 =e_{\theta+\theta'}(x)
 \frac1{|D_I(x)|}\sum_{y\in D_I(x)}e_{\theta-\theta'}(y-x).
\end{equation}
By \eqref{eq:central-size}, \eqref{eq:interval-character}
and \eqref{eq:slow-character}, the last average has absolute
value at most $Ct^{22}$ if $\|\theta-\theta'\|_\T>t^{-22}/|I|$,
and differs from $1$ by at most $Ct^{22}$ if
$\|\theta-\theta'\|_\T<t^{22}/|I|$. We have taken the exponent
$22$ so that even after multiplication by the square of the
sum in \eqref{eq:greedy-count} the error is at most $Ct^2$.

Let $I\subsetneq K$ be intervals of $\mathcal D$. In comparing
the two averages of the same polynomial, the only pairs of
frequencies for which the preceding estimates do not suffice
are those satisfying
\begin{equation}\label{eq:selection-pair}
 \frac{t^{22}}{|K|}\le\|\theta-\theta'\|_\T\le\frac{t^{-22}}{|I|}.
\end{equation}
Indeed, for all other pairs the last average in
\eqref{eq:selection-characters} is either close to $1$
on both intervals or small on both intervals.

To compare $H_I(g_I)$ with $H_K(g_K)$ we shall omit from
$g_I$ the terms added after $K$ and, from both polynomials,
at least one term from each pair in $g_K$ satisfying
\eqref{eq:selection-pair}. If the two averages differ
considerably, the sum of the absolute values of the
coefficients of the omitted terms must be large. In the
proof of the next lemma we show how to choose these terms
so that, in comparing the averages over a sequence of
nested intervals, each term is omitted at most $C\log^2(2/t)$
times.

\begin{lemma}\label{lem:selection-count}
Under the hypotheses of Proposition~\ref{prop:selection},
let $0<t\le1/2$ and let $g_I$ and $B_I$ be as above.
There exist absolute constants $C_1\ge1$ and $C>0$ with
the following property. Suppose that
$I_1\supsetneq\cdots\supsetneq I_m$ are intervals of
$\mathcal D$ with $B_{I_m}\le t^{-2}$. Assume that
\[
 |H_{I_1}(g_{I_1})(x)|>C_1t
 \qquad\text{for some }x\in I_1^\circ
\]
and that for each $2\le j\le m$ we have
\begin{equation}\label{eq:selection-jump}
 |H_{I_j}(g_{I_j})(x)-H_{I_{j-1}}(g_{I_{j-1}})(x)|>C_1t
\end{equation}
for some $x\in I_j^\circ\cap I_{j-1}^\circ$.
Then
\begin{equation}\label{eq:selection-count}
 m\le Ct^{-10}\log^2(2/t)B_{I_m}.
\end{equation}
\end{lemma}

\begin{proof}
All the terms of $g_{I_1},\ldots,g_{I_m}$ occur in
$g_{I_m}$. We shall count frequencies using $g_{I_m}$ in every
comparison. This allows us to vary the radius of a
neighborhood while keeping the frequencies being counted
fixed. More precisely, for $\nu\in\Lambda_{I_m}$
and $r>0$, set
\[
 n_\nu(r):=
 \big|\{\nu'\in\Lambda_{I_m}:
               \|\theta_\nu-\theta_{\nu'}\|_\T\le r\}\big|.
\]
As before, we count all occurrences of each frequency.
Let $h$ be the smallest positive integer with
$3^h\ge4t^{-22}$.

Fix $2\le j\le m$ and write $K=I_{j-1}$, $I=I_j$.
Consider the indices $\nu\in\Lambda_K$ for which
\begin{equation}\label{eq:selection-growth}
 n_\nu(3^h/|I|)\ge2n_\nu(3^{-h}/|K|).
\end{equation}
We claim that if $\nu,\nu'\in\Lambda_K$ and their
frequencies satisfy \eqref{eq:selection-pair}, then
\eqref{eq:selection-growth} holds for at least one of
the two indices. In fact, the balls about these frequencies
of radius $3^{-h}/|K|\le t^{22}/(4|K|)$ are disjoint.
Both are contained in either of the balls of radius
$3^h/|I|$ about the same frequencies, since
\[
 \|\theta_\nu-\theta_{\nu'}\|_\T+\frac{3^{-h}}{|K|}
 \le\frac{t^{-22}}{|I|}+\frac{t^{22}}{4|K|}
 \le\frac{3^h}{|I|}.
\]
Thus the number of terms in either larger ball is at least
the sum of the numbers in the two smaller balls. Taking
the smaller of the latter two numbers proves the claim.

Let $p$ be the polynomial obtained from $g_K$ by omitting
the terms satisfying \eqref{eq:selection-growth}. To obtain
$p$ from $g_I$, we must also omit the terms indexed by
$\Lambda_I\setminus\Lambda_K$. Denote by $\Lambda'_j$ the
set of all indices omitted from $g_I$ in this way. We claim
that, for a sufficiently large absolute constant $C_1$
in \eqref{eq:selection-jump},
\begin{equation}\label{eq:selection-omitted}
 \sum_{\nu\in\Lambda'_j}|a_\nu|>t^2.
\end{equation}
Otherwise,
\[
 \max\{\|g_I-p\|_\infty,\|g_K-p\|_\infty\}\le t^2.
\]
Since $B_K\le B_I\le B_{I_m}\le t^{-2}$, we can apply
\eqref{eq:greedy-norm} on both intervals. Together with
\eqref{eq:selection-cs}, this gives, for $x\in I^\circ\cap K^\circ$,
\[
 |H_I(g_I)(x)-H_I(p)(x)|+
 |H_K(g_K)(x)-H_K(p)(x)|\le Ct.
\]
On the other hand, by the preceding claim, any two
frequencies $\theta,\theta'$ of $p$ satisfy
\[
 \|\theta-\theta'\|_\T<\frac{t^{22}}{|K|}
 \qquad\text{or}\qquad
 \|\theta-\theta'\|_\T>\frac{t^{-22}}{|I|}.
\]
Thus, expanding $H_I(p)$ and $H_K(p)$ and using the estimates
following \eqref{eq:selection-characters} and \eqref{eq:greedy-count},
we obtain
\[
 |H_I(p)(x)-H_K(p)(x)|
 \le Ct^{22}\left(\sum_{\nu\in\Lambda_I}|a_\nu|\right)^2
 \le Ct^2.
\]
Combining the last two estimates contradicts
\eqref{eq:selection-jump} for $C_1$ sufficiently large.
This proves \eqref{eq:selection-omitted}. For $j=1$ we set
$\Lambda'_1=\Lambda_{I_1}$. In this case our hypothesis on
$H_{I_1}(g_{I_1})$ gives
\[
 t^4<C_1t<\left(\sum_{\nu\in\Lambda'_1}|a_\nu|\right)^2,
\]
which again yields \eqref{eq:selection-omitted}.

It remains to estimate how many of the sets $\Lambda'_j$
can contain a given index $\nu\in\Lambda_{I_m}$.
For the smallest $j$ such that $\nu\in\Lambda_{I_j}$,
we have $\nu\in\Lambda'_j$ by definition. For any subsequent
$j$ with $\nu\in\Lambda'_j$, the number $n_\nu(r)$ at
least doubles as $r$ runs through the interval
\[
 \left[\frac{3^{-h}}{|I_{j-1}|},\frac{3^h}{|I_j|}\right].
\]
These intervals of radii may overlap. However, if
$k\ge j+2h+1$, then $|I_{k-1}|\le3^{-2h}|I_j|$, so that
\[
 \frac{3^h}{|I_j|}\le\frac{3^{-h}}{|I_{k-1}|}.
\]
Consequently, for the indices $j$ in any one residue class
modulo $2h+1$, the successive doublings occur on intervals
with disjoint interiors. Since $n_\nu$ is nondecreasing
and takes values between $1$ and $|\Lambda_{I_m}|$, there
are at most $\log_2|\Lambda_{I_m}|$ such doublings in each
class. As $h\le C\log(2/t)$ and $|\Lambda_{I_m}|\le t^{-18}$,
each index belongs to at most $C\log^2(2/t)$ sets $\Lambda'_j$.
Using \eqref{eq:selection-omitted} and \eqref{eq:greedy-count}
we conclude that
\[
 mt^2\le\sum_{j=1}^m\sum_{\nu\in\Lambda'_j}|a_\nu|
 \le C\log^2(2/t)\sum_{\nu\in\Lambda_{I_m}}|a_\nu|
 \le Ct^{-8}\log^2(2/t)B_{I_m},
\]
as desired.
\end{proof}

\subsection{Reduction to a smaller family of intervals}

We continue to assume the hypotheses of
Proposition~\ref{prop:selection}. Given $\mathcal A\subseteq\mathcal D$
and $0<t\le1/2$, we
shall find a subfamily $\mathcal A'\subseteq\mathcal A$
satisfying
\begin{equation}\label{eq:selection-reduced}
 \sum_{I\in\mathcal A'}|I|\le C_0 t^{-11}|E|
\end{equation}
and
\begin{equation}\label{eq:selection-mean}
 \sum_{x\in E}(V_{\mathcal A}(x)-V_{\mathcal A'}(x))
 \le C\left(t|E|+t^{12}\sum_{I\in\mathcal A}|I|\right),
\end{equation}
where $C_0$ and $C$ are absolute constants.

We first remove from $E$ the points $x$ for which
$B_{\{x\}}>t^{-2}$ and the sets in
\eqref{eq:selection-chebyshev} for all $I\in\mathcal A$
with $B_I\le t^{-2}$. If $E'$ is the remaining set, then
by \eqref{eq:greedy-budget} and \eqref{eq:selection-chebyshev}
we have
\[
 |E\setminus E'|\le t^2|E|+Ct^{12}\sum_{I\in\mathcal A}|I|.
\]
Thus, whenever $y\in E'\cap I^\circ$ and $I\in\mathcal A$,
\begin{equation}\label{eq:selection-accuracy}
 B_I\le B_{\{y\}}\le t^{-2},\qquad
 |H_I(u)(y)-H_I(g_I)(y)|\le t.
\end{equation}

Consider the intervals of $\mathcal A$ in decreasing order
of length, taking intervals of the same length in any order.
If $\mathcal B$ is the family of intervals already retained,
we retain $I$ precisely when
\begin{equation}\label{eq:selection-increase}
 \operatorname{Im}H_I(u)(y)>V_{\mathcal B}(y)+(C_1+2)t
 \qquad\text{for some } y\in E'\cap I^\circ,
\end{equation}
where $C_1$ is the constant in Lemma~\ref{lem:selection-count}.
Recall that $V_{\mathcal B}(y)=0$ if $y$ belongs to none
of the middle thirds of the intervals in $\mathcal B$.
Denote by $\mathcal A'$ the family of retained intervals.
For each interval that was omitted, the reverse inequality
in \eqref{eq:selection-increase} holds throughout $E'\cap I^\circ$
with $V_{\mathcal B}$ replaced by $V_{\mathcal A'}$. Hence
\[
 V_{\mathcal A}(y)\le V_{\mathcal A'}(y)+(C_1+2)t,
 \qquad y\in E'.
\]
Since $0\le V_{\mathcal A}\le1$, this and the estimate for
$|E\setminus E'|$ give \eqref{eq:selection-mean}.

To prove \eqref{eq:selection-reduced}, fix $x\in J$ and
consider all the intervals in $\mathcal A'$ whose middle
thirds contain $x$. If there are any such intervals, we
can write them in the order
\[
 I_1\supsetneq\cdots\supsetneq I_m.
\]
Since the middle thirds are themselves intervals in
$\mathcal D$ and have $x$ in common, we also have
$I_1^\circ\supseteq\cdots\supseteq I_m^\circ$.
For each $j$ let $y_j\in E'\cap I_j^\circ$ be a point at
which \eqref{eq:selection-increase} held when $I_j$ was
retained. In particular, by \eqref{eq:selection-accuracy},
$B_{I_m}\le t^{-2}$ and $|H_{I_1}(g_{I_1})(y_1)|>C_1t$.
For $j\ge2$ we have $y_j\in I_{j-1}^\circ$, and $I_{j-1}$
was already retained when $I_j$ was considered. Thus
\[
 \operatorname{Im}H_{I_j}(u)(y_j)>
 \operatorname{Im}H_{I_{j-1}}(u)(y_j)+(C_1+2)t.
\]
Using \eqref{eq:selection-accuracy} on both intervals
at $y_j$ gives \eqref{eq:selection-jump}. Notice that
$x$ need not belong to $E'$.

It follows from Lemma~\ref{lem:selection-count} and
$B_{I_m}\le B_{\{x\}}$ that
\[
 \sum_{I\in\mathcal A'}\chi_{I^\circ}(x)
 \le Ct^{-10}\log^2(2/t)B_{\{x\}},\qquad x\in J.
\]
Summing over $x$ and recalling that $|I|\le3|I^\circ|$,
by \eqref{eq:greedy-budget} we obtain
\[
 \sum_{I\in\mathcal A'}|I|
 \le Ct^{-10}\log^2(2/t)|E|\le C_0t^{-11}|E|
\]
for a sufficiently large absolute constant $C_0$. This
proves \eqref{eq:selection-reduced}.

\subsection{Proof of Proposition~\ref{prop:selection}}

\begin{proof}
If we take $\mathcal A=\mathcal D$ in
\eqref{eq:selection-mean}, the last sum depends on the
size of $J$ and the number of subdivisions. To avoid
this dependence, we compare the least mean errors
corresponding to two bounds for the total length.

More precisely, for $0<t\le1/2$ let
\[
 d(t):=\min_{\mathcal A}\frac1{|E|}\sum_{x\in E}
              (V_{\mathcal D}(x)-V_{\mathcal A}(x)),
\]
where the minimum is taken over all $\mathcal A\subseteq\mathcal D$
satisfying $\sum_{I\in\mathcal A}|I|\le C_0t^{-11}|E|$.
The empty family satisfies this bound and $\mathcal D$
is finite, so the minimum exists. Let $\mathcal A$ attain
the minimum defining $d(t/2)$. By \eqref{eq:selection-reduced}
the corresponding $\mathcal A'$ obtained with parameter $t$
is among the families considered in $d(t)$. Hence, by
\eqref{eq:selection-mean},
\[
 d(t)\le d(t/2)+C\big(t+C_0t^{12}(t/2)^{-11}\big)
       \le d(t/2)+Ct.
\]
Since $|E|>0$, the whole family $\mathcal D$ satisfies the
length bound for sufficiently small $t$. Thus $d(t)=0$
for all such $t$. Together with $0\le d(t)\le1$, this
ensures that
\[
 A:=\sup_{0<t\le1/2}\frac{d(t)}t<\infty.
\]
So far the finiteness of $A$ depends on the family
$\mathcal D$. Dividing the inequality for $d(t)$ by $t$
and taking the supremum gives $A\le A/2+C$. Thus
$d(t)\le 2Ct$ with an absolute constant.

Take $t=\kappa\lambda$, where $0<\kappa\le1/2$, and let
$\mathcal A_0$ attain the minimum defining $d(t)$. We have
$\sum_{I\in\mathcal A_0}|I|\le C_0(\kappa\lambda)^{-11}|E|$
and
\[
 |\{x\in E:V_{\mathcal D}(x)-V_{\mathcal A_0}(x)>\lambda/10\}|
 \le\frac{10}{\lambda}d(t)|E|\le C\kappa|E|.
\]
By \eqref{eq:selection-normalization} and
\eqref{eq:prelim_localized}, we have $V_{\mathcal D}>\lambda/5$
on a subset of $E$ of cardinality at least $|E|/3$. Taking
$\kappa$ sufficiently small, we conclude that
$V_{\mathcal A_0}>\lambda/10$ on a subset of $E$ of
cardinality at least $(1/3-1/100)|E|$.

Finally, let $\cS$ consist of the intervals of $\mathcal A_0$
satisfying \eqref{eq:selection-density}. This family satisfies
\eqref{eq:selection-weight} by the bound for the total length
of $\mathcal A_0$. The union of the excluded intervals has
cardinality at most $|E|/100$. Indeed, it suffices to
sum the inequality $|I|<|E||Q\cap I|/(100|Q|)$ over the
maximal such intervals, which are pairwise disjoint.
On a subset of $E$ of cardinality at least
$(1/3-2/100)|E|\ge |E|/4$, we still have
$V_{\cS}>\lambda/10$. Now \eqref{eq:selection-normalization}
and \eqref{eq:central-size} give the desired conclusion
with $c_1=1/15$.
\end{proof}

\section{A local convolution estimate}\label{sec:local-domination}

Let $I$ be a triadic interval and suppose that $F\subseteq I$
is contained in a set $T$ as in Section~\ref{sec:sumsets}.
We wish to estimate $\Gamma^I_{F,Q}$ in terms of
$\Gamma^I_{T^+,Q}$. To see how a density bound on $F$
can be used for this purpose, observe that
\[
 |I|\Gamma^I_{F,Q}(x)=\sum_{y\in Q\cap I}\chi_F(2x-y).
\]
If we add $t$ to $2x-y$ and take the average over the
elements $t$ of a nonempty finite set $T'$, we obtain
\[
 \frac1{|T'|}\sum_{t\in T'}\chi_F(2x-y+t)
 =\frac{|F\cap(2x-y+T')|}{|T'|}.
\]
Thus we can use an upper bound for the density of $F$
on translates of $T'$. Moreover, if $T-T'\subseteq T^+$,
this average vanishes unless $2x-y\in T^+$. The question
is how to choose $T'$ so that we can compare the original
convolution with such averages.

Recall that in forming the integral $\mathcal I$ we choose
one interval for each point retained. Thus we shall need
to estimate the sum of $\Gamma^I_{F,Q}$ over the subset
of $I$ for which this particular interval was chosen.
For this reason we estimate the positive part of the
difference of two localized convolutions. As usual, we
write $a_+=\max\{a,0\}$ for $a\in\R$.

\begin{proposition}\label{prop:local-domination}
There exist absolute constants $q_0\ge4$ and $C,C_*\ge1$
with the following property. Let $q\ge q_0$ and $m'\ge2$
be integers. Suppose that
\begin{equation}\label{eq:local-parameters}
 m=q^{100}m',\qquad \log m\le200q,\qquad 1\le R\le q^{23}.
\end{equation}
Let $I$ be a triadic interval of length $L$ and let $L_*$
be an integer with $L_*\ge L$. Let $T\in\mathcal T(R,m,L_*)$
and fix any $X\subseteq T$ satisfying
\eqref{eq:sumset-conditions} at length $L_*$. In
\eqref{eq:enlargements} take
\begin{equation}\label{eq:choice-enlargement}
 d=q^{90}m'.
\end{equation}
Let $F\subseteq T\cap I$ and let $Q\subseteq\Z$ be finite.
Suppose that $\alpha\ge0$ and
\begin{equation}\label{eq:local-density}
 |F\cap T'|\le\alpha|T'|\qquad
 \text{for all }T'\in\mathcal T(R+C_*q^{21},m',L).
\end{equation}
Then
\begin{equation}\label{eq:local-domination}
 \sum_{x\in I}\big(\Gamma^I_{F,Q}(x)
             -16\alpha\,\Gamma^I_{T^+,Q}(x)\big)_+
 \le C\exp(-q)|T^+\cap 3I|.
\end{equation}
\end{proposition}

Note that the set $T$ containing $F$ may be given at a length larger than $|I|$, whereas the density condition
\eqref{eq:local-density} concerns only sets at length $|I|$.
In Section~\ref{sec:distribution} we shall use the factor
$|T^+\cap 3I|$ on the right-hand side of
\eqref{eq:local-domination} to sum the errors over $T$.

In the proof we shall construct a set $T'$ as in
\eqref{eq:local-density} on which to average. In passing
from $T$ to $T'$ we decrease the number of summands from
$m$ to $m'$. What matters for our purposes is that the
increase in $R$ depends only on $q$. We shall first prove
two lemmas concerning translations of a convolution and
then use them to construct $T'$.

\subsection{Approximate periods of a convolution}\label{sec:translates}

Croot and Sisask~\cite{CS} developed a probabilistic method for constructing approximate periods of convolutions. Here we use an extremal argument instead.

Suppose that $A_1$ and $A_2$ are nonempty finite subsets
of $\Z$ and that, for most pairs $(a_1,a_2)\in A_1\times A_2$,
the difference $a_1-a_2$ belongs to a given set $S$.
We wish to find many integers $t$ such that this is still
the case after adding $t$ to each of the differences.
For this purpose consider the function
\begin{equation}\label{eq:aux-phi}
 \Phi(z):=\frac1{|A_1||A_2|}
 \sum_{a_1\in A_1}\sum_{a_2\in A_2}\chi_S(z+a_1-a_2),
 \qquad z\in\Z.
\end{equation}
Given a function $f$ on $\Z$, write
$\Delta_t f(z)=f(z+t)-f(z)$. We call $t$ an approximate
period of $\Phi$ on a set if $|\Delta_t\Phi|$ is small
on that set. We specify the bound in each instance.

In the application, $A_1,A_2$ will be subsets of a set
$B$ which may itself occupy a very small part of an
interval. We shall use the densities of $A_1$ and $A_2$
in $B$. To this end we choose the translations from
differences of elements of a smaller set $U$ such that
adding several copies of $U$ to $B$ at most doubles the
cardinality of $B$.

\begin{lemma}\label{lem:relative-periods}
Let $B,U$ be finite symmetric subsets of $\Z$ containing
zero and suppose that, for a positive integer $\ell$,
\begin{equation}\label{eq:relative-growth}
 |B+(\ell+1)U|\le2|B|.
\end{equation}
Let $q\ge 2$, $A_1,A_2\subseteq B$ and $S\subseteq B-B$,
where
\begin{equation}\label{eq:relative-densities}
 |A_1|,\ |A_2|\ge\exp(-q^2)|B|.
\end{equation}
Let $\Phi$ be given by \eqref{eq:aux-phi}. For every
nonempty $D\subseteq U$ and $0<r\le1$ there is a subset
$D'\subseteq D$ such that
\begin{equation}\label{eq:relative-size}
 |D'|\ge\exp(-Cq^4/r^2)|D|
\end{equation}
and
\begin{equation}\label{eq:relative-periods}
 |\Delta_t\Phi(z)|\le r,\qquad t\in D'-D',\quad z\in\ell U,
\end{equation}
where $C$ is an absolute constant.
\end{lemma}

\begin{proof}
Given $u\in D$, let
\[
 g_u(y)=\frac1{|A_2|}\sum_{a\in A_2}\chi_S(y+u-a),
 \qquad y\in\Z.
\]
Then
\begin{equation}\label{eq:translate-mean}
 \Phi(z+u)=\frac1{|A_1|}\sum_{a\in A_1}g_u(z+a).
\end{equation}
Notice that $g_u(y)$ is the proportion of points of
$u-A_2$ belonging to $S-y$. We wish to find many $u$
for which the averages in \eqref{eq:translate-mean}
are close to the corresponding averages for a fixed
$v\in D$.

To this end, we shall give a weight to each $u\in D$.
The choice of the weights is suggested by the following
observation. If we multiply a nonnegative function by
$1+\tau$ on $S-y$, leaving it unchanged elsewhere, its
geometric mean on $u-A_2$ is multiplied by
$(1+\tau)^{g_u(y)}$. By using the factors $1+\tau$ and
$1-\tau$ on two copies of the same function we can thus
compare $g_u(y)$ and $g_v(y)$. Taking a large power
of the geometric mean will amplify the effect of this
difference. We shall choose the function so that the sum
of the weights is maximal.

Put
\[
 \Omega=B+(\ell+1)U,\qquad
 \tau=r/8,\qquad K=2q^2/\tau^2.
\]
We have $u-A_2\subseteq\Omega$ for $u\in D$ and
$z+A_1\subseteq\Omega$ for $z\in(\ell+1)U$. These two
inclusions will allow us to use the same set $\Omega$
for the geometric means and for the summation in
\eqref{eq:translate-mean}.

For a nonnegative function $f$ on $\Omega$, define
\[
 w_u(f)=\left(\prod_{b\in u-A_2}f(b)\right)^{K/|A_2|},
 \qquad
 \mathcal P(f)=\sum_{u\in D}w_u(f).
\]
Choose $p$ maximizing $\mathcal P(f)$ subject to
$\sum_{b\in\Omega}f(b)=1$. Such a maximum exists by
continuity on a compact set. Taking the constant function
$1/|\Omega|$ and using the arithmetic-geometric mean inequality
on each $u-A_2$, respectively, we obtain
\begin{equation}\label{eq:extremal-bounds}
 \mathcal P(p)\ge\frac{|D|}{|\Omega|^K},\qquad
 w_u(p)\le\left(\frac1{|A_2|}\sum_{b\in u-A_2}p(b)\right)^K
 \le\frac1{|A_2|^K}.
\end{equation}

For $y\in\Omega$ consider the functions
\[
 p_y^\pm(b)=p(b)\big(1\pm\tau\chi_S(y+b)\big),
 \qquad b\in\Omega.
\]
Both functions are nonnegative and their sums over $\Omega$
are $1+\tau c_y$ and $1-\tau c_y$, where
$c_y=\sum_{b\in\Omega}p(b)\chi_S(y+b)$. These sums are
positive since $0\le c_y\le1$. Dividing each function
by its sum and using maximality and the homogeneity of
$\mathcal P$ of degree $K$, we have
\begin{equation}\label{eq:opposite-products}
 \mathcal P(p_y^+)\mathcal P(p_y^-)
 \le (1-\tau^2 c_y^2)^K\mathcal P(p)^2
 \le \mathcal P(p)^2.
\end{equation}
On the other hand, by the definition of $g_u$,
\[
 w_u(p_y^\pm)=w_u(p)(1\pm\tau)^{K g_u(y)}.
\]
This identity also holds if $p$ vanishes at some point
of $u-A_2$. Since $\log(1\pm\tau)\ge\pm\tau-\tau^2$
and $0\le g_u\le1$, we deduce that
\begin{equation}\label{eq:weight-products}
 w_u(p_y^+)w_v(p_y^-)
 \ge w_u(p)w_v(p)
 \exp\big(K\tau(g_u(y)-g_v(y)-2\tau)\big).
\end{equation}

Consider now a pair $(u,v)\in D\times D$ for which
there exists $z\in(\ell+1)U$ satisfying
\begin{equation}\label{eq:positive-oscillation}
 \Phi(z+u)-\Phi(z+v)>r/2.
\end{equation}
Recalling that $z+A_1\subseteq\Omega$, summing
\eqref{eq:weight-products} over $y=z+a$, $a\in A_1$,
and applying Jensen's inequality to the exponential
function, we obtain
\begin{align*}
 \sum_{y\in\Omega} w_u(p_y^+)w_v(p_y^-)
 &\ge |A_1|w_u(p)w_v(p)
  \exp\big(K\tau(\Phi(z+u)-\Phi(z+v)-2\tau)\big)\\*
 &\ge |A_1|\exp(2K\tau^2)w_u(p)w_v(p),
\end{align*}
where we used \eqref{eq:translate-mean} and $r/2=4\tau$.

The point $z$ in \eqref{eq:positive-oscillation} may
depend on the pair, but the sum on the left is over
the same set $\Omega$ for every pair. Let $\mathcal E$
consist of the pairs $(u,v)$ such that
\eqref{eq:positive-oscillation} holds for either $(u,v)$
or $(v,u)$ at some $z\in(\ell+1)U$. Summing the preceding
inequality and using \eqref{eq:opposite-products} gives
\begin{align*}
 \sum_{(u,v)\in\mathcal E} w_u(p)w_v(p)
 &\le\frac{2\exp(-2K\tau^2)}{|A_1|}
       \sum_{y\in\Omega}\mathcal P(p_y^+)\mathcal P(p_y^-)\\*
 &\le 4\exp(-3q^2)\mathcal P(p)^2
 \le \tfrac12\mathcal P(p)^2.
\end{align*}
Here we used $2K\tau^2=4q^2$ and
$|\Omega|/|A_1|\le2\exp(q^2)$, which follows from
\eqref{eq:relative-growth} and \eqref{eq:relative-densities}.

The sum of $w_u(p)w_v(p)$ over the remaining pairs is
at least $\mathcal P(p)^2/2$. Since $\sum_{v\in D}w_v(p)
=\mathcal P(p)>0$, there exists $v_0\in D$ for which
\[
 D'=\{u\in D:(u,v_0)\notin\mathcal E\}
 \quad\text{satisfies}\quad
 \sum_{u\in D'}w_u(p)\ge\tfrac12\mathcal P(p).
\]
Thus, by \eqref{eq:extremal-bounds},
\[
 |D'|\ge\tfrac12 |A_2|^K\mathcal P(p)
 \ge\frac{|D|}{2}\left(\frac{|A_2|}{|\Omega|}\right)^K
 \ge |D|\exp(-Cq^4/r^2),
\]
since $|\Omega|/|A_2|\le2\exp(q^2)$ and $K=128q^2/r^2$.
Finally, let $u,v\in D'$ and $z\in\ell U$. Then
$z-v\in(\ell+1)U$. Comparing both $\Phi(z-v+u)$ and
$\Phi(z-v+v)$ with $\Phi(z-v+v_0)$ gives
\eqref{eq:relative-periods}.
\end{proof}

\subsection{Sums of approximate periods}\label{sec:amplification}

We now wish to find a set $V$ such that $\Phi$ stays
close to $\Phi(0)$ on sums of many elements of $V-V$.
If we were to add the errors in
\eqref{eq:relative-periods} for a sum of $2^k$ terms,
we would need to take $r$ of order $2^{-k}$. In view of
\eqref{eq:relative-size}, this would give too small a
lower bound for the cardinality of $V$.

We shall average $\Phi$ over a set of approximate periods. To see the advantage of doing this, observe that
\begin{equation}\label{eq:double-difference}
 2\Delta_t f=\Delta_{2t}f-\Delta_t^2 f,
 \qquad \Delta_t^2 f=\Delta_t(\Delta_t f).
\end{equation}
Suppose that translation by $t$ changes the average of
any bounded function $g$ by at most $\|g\|_\infty/k$.
Applying this estimate with $g=\Delta_t f$, we can bound
the second difference of the average of $f$ by
$\|\Delta_t f\|_\infty/k$. The first
term on the right of \eqref{eq:double-difference} involves
the translation by $2t$. This suggests choosing the set
over which we average so that the same estimate holds for
$t,2t,\ldots,2^{k-1}t$. We shall see that averaging $k$
times then gives a bound of order $2^{-k}$ for the first
difference of the resulting function.

\begin{lemma}\label{lem:many-sums}
There is an absolute constant $C_0\ge1$ with the
following property. Let $q\ge2$ and let $k\ge7$ be an
integer. Set
\[
 n=\lceil C_0 q^4 k^3\rceil.
\]
Let $Y,U,B$ be finite symmetric subsets of $\Z$ containing
zero and satisfying
\begin{equation}\label{eq:two-sumsets}
\begin{split}
 2^k nY&\subseteq U,\qquad |U+2^k nY|\le2|U|,\\
 |B+(10k+1)U|&\le2|B|.
\end{split}
\end{equation}
Let $A_1,A_2\subseteq B$ satisfy \eqref{eq:relative-densities}
and let $S\subseteq B-B$. If $\Phi$ in \eqref{eq:aux-phi}
satisfies $\Phi(0)\ge7/8$, then there exists $V\subseteq Y$
such that
\begin{equation}\label{eq:many-sums}
 |V|\ge\exp(-Cq^{12}k^9)|Y|,\qquad
 \Phi(t)>1/2\quad\text{for all }t\in 2^{k-7}(V-V),
\end{equation}
where $C$ is an absolute constant.
\end{lemma}

\begin{proof}
We first choose a set of approximate periods in $U$.
Taking $\ell=10k$, $D=U$ and $r=1/(100k)$ in
Lemma~\ref{lem:relative-periods}, we obtain a subset
$U'\subseteq U$ such that
\begin{equation}\label{eq:coarse-accuracy}
 |U'|\ge \exp(-C_1q^4k^2)|U|,\qquad
 |\Delta_t\Phi(z)|\le r\quad(t\in U'-U',\ z\in10kU)
\end{equation}
for an absolute constant $C_1$. Fix $u_0\in U'$ and put
$U_0=U'-u_0$. We wish to average over a set which changes
very little upon addition of certain translations. To
obtain such a set we shall enlarge $U_0$ by adding to
its elements sums of at most $n$ integers. We choose
these integers to be approximate periods of $\Phi$ with
error at most $r/n$ on $10kU$. Thus the total error
introduced by the enlargement will be at most $r$.

To this end we use Lemma~\ref{lem:relative-periods} with
$\ell=10k$ and accuracy $r/n$ on sets of the form
$2^j\cdot V_j=\{2^jv:v\in V_j\}$, where $V_j\subseteq Y$.
In fact, starting with $V_0=Y$, suppose that we have
chosen $V_j$ for some $0\le j<k$. By \eqref{eq:two-sumsets},
\[
 2^j\cdot V_j\subseteq 2^jY\subseteq 2^knY\subseteq U.
\]
Applying the lemma with $D=2^j\cdot V_j$ and taking the
inverse image of the resulting subset under $v\mapsto2^jv$,
we obtain $V_{j+1}\subseteq V_j$ satisfying
\[
 |V_{j+1}|\ge\exp(-Cq^4k^2n^2)|V_j|
\]
and
\[
 |\Delta_{2^jt}\Phi(z)|\le r/n,\qquad
 t\in V_{j+1}-V_{j+1},\quad z\in10kU.
\]
Here we used the injectivity of multiplication by $2^j$
on $\Z$. Putting $V=V_k$, we have
\[
 |V|\ge\exp(-Cq^4k^3 n^2)|Y|
 \ge\exp(-Cq^{12}k^9)|Y|,
\]
where the constant in the last inequality depends only on
the absolute constant $C_0$. Since the sets $V_j$ are
nested, the set
\[
 Z=\bigcup_{j=0}^{k-1}2^j\cdot(V-V)
\]
satisfies
\begin{equation}\label{eq:fine-accuracy}
 |\Delta_t\Phi(z)|\le r/n,\qquad t\in Z,\quad z\in10kU.
\end{equation}
Moreover, $V-V\subseteq 2Y$, so $Z\subseteq 2^kY$.

For $1\le i\le n$ let $U_i=U_0+iZ$. Since $0\in Z$,
these sets are increasing. By \eqref{eq:two-sumsets},
\[
 U_n\subseteq (U+2^knY)-u_0\subseteq 3U,\qquad
 |U_n|\le 2|U|.
\]
It follows from \eqref{eq:coarse-accuracy} that
\[
 \prod_{i=0}^{n-1}\frac{|U_{i+1}|}{|U_i|}
 =\frac{|U_n|}{|U_0|}\le 2\exp(C_1q^4k^2).
\]
Choose $C_0$ sufficiently large in terms of $C_1$ so that
$n/(4k)>\log 2+C_1q^4k^2$. Since
$\log(1+1/(2k))\ge 1/(4k)$, there is some $0\le i<n$
for which $A=U_i$ satisfies
\[
 |A+Z|\le\left(1+\frac1{2k}\right)|A|.
\]
This choice of $C_0$ is possible since $C_1$ was obtained
at accuracy $r$, independently of $n$.

We now verify the two estimates that we shall use
when averaging over $A$. First, for any $a\in A$ and $z\in4kU$
we have
\begin{equation}\label{eq:period-on-A}
 |\Delta_a\Phi(z)|\le 2r.
\end{equation}
Indeed, write $a=a_0+t_1+\cdots+t_i$, where $a_0\in U_0$
and $t_j\in Z$. Since $U_n\subseteq3U$, the points
$z+a_0+t_1+\cdots+t_j$ for $0\le j\le i$ all belong to
$(4k+3)U\subseteq10kU$. Thus \eqref{eq:coarse-accuracy}
and \eqref{eq:fine-accuracy} give the bound $r+ir/n\le2r$.

Second, for any bounded function $f$ on $\Z$, let
\[
 \mathcal A f(z)=\frac1{|A|}\sum_{a\in A}f(z+a).
\]
For $t\in Z$, both $A$ and $A+t$ are contained in $A+Z$
and have the same cardinality. Hence
$|(A+t)\mathbin{\triangle} A|\le2(|A+Z|-|A|)\le|A|/k$,
where $\triangle$ denotes the symmetric difference. It
follows by cancellation of the terms common to the two
averages that
\begin{equation}\label{eq:average-difference}
 \|\Delta_t \mathcal A f\|_\infty\le\frac1k\|f\|_\infty,\qquad t\in Z.
\end{equation}
We shall use the fact that \eqref{eq:average-difference}
holds on all of $\Z$ and for every bounded $f$.

Let $\Phi_0=\Phi$ and $\Phi_h=\mathcal A\Phi_{h-1}$ for $1\le h\le k$.
For $t\in V-V$ we claim that
\begin{equation}\label{eq:dyadic-induction}
 \|\Delta_{2^jt}\Phi_h\|_\infty
 \le 2\left(\frac{1+1/k}{2}\right)^h,
 \qquad 0\le j\le k-h.
\end{equation}
For $h=0$ this follows from $0\le\Phi\le1$. Suppose the
claim holds for $h-1$, where $1\le h\le k$, and put
$w=2^jt$ with $0\le j\le k-h$. Then $w\in Z$. Since $\mathcal A$
commutes with translations, \eqref{eq:double-difference}
gives
\[
 2\Delta_w\Phi_h
 =\mathcal A\Delta_{2w}\Phi_{h-1}-\Delta_w \mathcal A(\Delta_w\Phi_{h-1}).
\]
Using $\|\mathcal A f\|_\infty\le\|f\|_\infty$ in the first term
and \eqref{eq:average-difference} in the second, we have
\[
 2\|\Delta_w\Phi_h\|_\infty
 \le\|\Delta_{2w}\Phi_{h-1}\|_\infty
    +\frac1k\|\Delta_w\Phi_{h-1}\|_\infty.
\]
The induction hypothesis applies to both terms, since
$j+1\le k-(h-1)$. This proves \eqref{eq:dyadic-induction}.
Taking $h=k$ and using $(1+1/k)^k\le\exp(1)$ gives
\[
 \|\Delta_t\Phi_k\|_\infty\le 2\exp(1)2^{-k},
 \qquad t\in V-V.
\]

It remains to pass from $\Phi_k$ to $\Phi$. Since
$A\subseteq3U$, for $z\in U$ and $a_1,\ldots,a_k\in A$
all the points $z+a_1+\cdots+a_j$, $0\le j\le k$, belong
to $(1+3k)U\subseteq4kU$. Thus, by \eqref{eq:period-on-A},
\begin{align*}
 |\Phi_k(z)-\Phi(z)|
 &\le\frac1{|A|^k}\sum_{a_1,\ldots,a_k\in A}
       |\Phi(z+a_1+\cdots+a_k)-\Phi(z)|\\*
 &\le 2kr=1/50,\qquad z\in U.
\end{align*}
Now, if $t\in 2^{k-7}(V-V)$, then
$t\in 2^{k-6}Y\subseteq U$. Writing $t$ as a sum of
$2^{k-7}$ differences and using the uniform estimate
for $\Phi_k$ on each difference, we obtain
\[
 \Phi(t)\ge\Phi(0)-\frac2{50}
       -2^{k-7}\,2\exp(1)2^{-k}>\frac12.
\]
This proves \eqref{eq:many-sums}.
\end{proof}

\subsection{Short differences and sums of sets}\label{sec:short-differences}

We return to the notation of Proposition~\ref{prop:local-domination}.
We have to choose $B$ before we know the sets $A_1,A_2$
and $S$ in \eqref{eq:aux-phi}. We shall choose $B$ so that
the conclusion of Lemma~\ref{lem:many-sums} can be used
for all such sets satisfying the required density estimates.
We also have to relate two spatial lengths, since the
subset $X$ of $T$ is given at length $L_*$ and the
convolution is taken on an interval of length $L\le L_*$.

\begin{lemma}\label{lem:translated-differences}
Let $q,m,m',R,d,L,L_*,T$ and $X$ be as in
Proposition~\ref{prop:local-domination}. There is a
symmetric set $B$ containing zero such that
\begin{equation}\label{eq:choice-B}
 B\subseteq\{z\in\Z:|z|\le L/100\},\qquad
 8B\subseteq d(X-X),
\end{equation}
with the following property. If $A_1,A_2\subseteq B$
satisfy \eqref{eq:relative-densities}, $S\subseteq B-B$
and $\Phi$ in \eqref{eq:aux-phi} satisfies $\Phi(0)\ge7/8$,
then there is a set $T'\in\mathcal T(R+C_*q^{21},m',L)$
such that
\begin{equation}\label{eq:translated-differences}
 T'\subseteq 4B,\qquad \Phi(t)>1/2\quad\text{for all }t\in T'.
\end{equation}
Here $q_0$ and $C_*$ in Proposition~\ref{prop:local-domination}
are sufficiently large absolute constants.
\end{lemma}

\begin{proof}
We first choose the set $Y$ in Lemma~\ref{lem:many-sums}.
To ensure that every element of $mY$ has absolute value
at most $L/100$, we take
\[
 Y=(X-X)\cap\big\{z\in\Z:\, |z|\le L/(100m)\big\}.
\]
We have
\begin{equation}\label{eq:short-differences}
 |Y|\ge \frac{\exp(-R)}{101m}L,\qquad
 mY\subseteq\{z\in\Z:|z|\le L/100\}.
\end{equation}
Indeed, divide an interval of length $L_*$ containing $T$
into consecutive intervals of length $\lfloor L/(100m)\rfloor+1$,
allowing the last one to be shorter. There are at most
$100mL_*/L+1\le101mL_*/L$ such intervals. Hence one of
them contains at least $|X|L/(101mL_*)$ points of $X$.
Subtracting one of these points from all of them and using
$|X|\ge\exp(-R)L_*$ gives the first assertion. The second
follows from the definition of $Y$. This also proves
\eqref{eq:short-differences} when $L<100m$, in which
case $Y=\{0\}$.

We shall use the following consequence of
\eqref{eq:short-differences}. For any positive integer $a$
with $(q^{24}+1)a\le m$, there exists a multiple $u$ of
$a$ such that
\begin{equation}\label{eq:slow-growth}
 a\le u\le q^{24}a,\qquad |(u+a)Y|\le2|uY|.
\end{equation}
In fact, $0\in Y$ and $|mY|\le 2\lfloor L/100\rfloor+1\le L$,
so
\[
 \log\frac{|mY|}{|Y|}\le R+\log(101m)
 \le q^{23}+\log101+200q<q^{24}\log 2
\]
for $q$ sufficiently large. Thus the cardinality cannot
more than double at every passage from $jaY$ to $(j+1)aY$,
$1\le j\le q^{24}$.

We now choose $k$ so that the number of summands in
\eqref{eq:many-sums} allows us to apply this same argument
once more, with $m'$ summands added at a time. Take
\begin{equation}\label{eq:choice-k}
 k=7+\left\lceil\log_2\big((q^{24}+1)m'\big)\right\rceil,
 \qquad n=\lceil C_0 q^4 k^3\rceil,
\end{equation}
where $C_0$ is given by Lemma~\ref{lem:many-sums}. Since
$\log m'\le\log m\le200q$, we have
\begin{equation}\label{eq:bounds-kn}
 k\le Cq,\qquad n\le Cq^7,\qquad
 (q^{24}+1)m'\le 2^{k-7},\qquad 2^k\le512q^{24}m'.
\end{equation}

To obtain the first line of \eqref{eq:two-sumsets},
we apply \eqref{eq:slow-growth}
with $a=2^kn$. Indeed, $a\le Cq^{31}m'$, so that
$(q^{24}+1)a\le Cq^{55}m'\le m$ for $q$ sufficiently
large, by \eqref{eq:local-parameters}. For the resulting
$u$ put $U=uY$. Then
\[
 2^knY\subseteq U,\qquad |U+2^knY|\le2|U|,\qquad
 u\le Cq^{55}m'.
\]
For the last estimate in \eqref{eq:two-sumsets}, we apply
\eqref{eq:slow-growth} with $a=(10k+1)u$. This time
$a\le Cq^{56}m'$ and $(q^{24}+1)a\le Cq^{80}m'\le m$.
Denoting the multiple of $a$ so obtained by $b$ and
putting $B=bY$, we have
\[
 |B+(10k+1)U|\le2|B|,\qquad b\le Cq^{80}m'.
\]
The sets $Y,U,B$ are symmetric and contain zero. Moreover,
$8b\le q^{90}m'=d$ for sufficiently large $q$. Thus
\eqref{eq:choice-B} follows from \eqref{eq:short-differences}
and $Y\subseteq X-X$.

Let $A_1,A_2,S$ and $\Phi$ satisfy the hypotheses of
the lemma for this choice of $B$. We may now apply
Lemma~\ref{lem:many-sums}. By \eqref{eq:many-sums},
\eqref{eq:short-differences} and \eqref{eq:bounds-kn},
the resulting set $V\subseteq Y$ satisfies
\begin{equation}\label{eq:additive-cost}
\begin{split}
 \log\frac L{|V|}
 &=\log\frac L{|Y|}+\log\frac{|Y|}{|V|}\\
 &\le R+\log(101m)+Cq^{12}k^9
 \le R+C_*q^{21}
\end{split}
\end{equation}
for an absolute constant $C_*$. In particular, the term
$R$ enters the bound in \eqref{eq:additive-cost} only
through the estimate of $L/|Y|$. To estimate $|Y|/|V|$
we used the densities of $A_1$ and $A_2$ in $B$ in
Lemmas~\ref{lem:relative-periods} and~\ref{lem:many-sums}.

Finally, by \eqref{eq:many-sums} and \eqref{eq:bounds-kn}
we have $\Phi(t)>1/2$
on $(q^{24}+1)m'(V-V)$. This set is contained in $4B$.
Indeed, $\Phi(t)>0$ implies $t\in S-A_1+A_2\subseteq4B$.
By \eqref{eq:choice-B}, $4B$ is contained in an interval
of length $L$. Also $|m'(V-V)|\ge|V|$, since it contains
$V-v_0$ for any $v_0\in V$. It follows from
\eqref{eq:additive-cost} that
\[
 \log\frac{|(q^{24}+1)m'(V-V)|}{|m'(V-V)|}
 \le\log\frac L{|V|}
 \le q^{23}+C_*q^{21}<q^{24}\log 2
\]
for sufficiently large $q$. Thus, as in the proof of
\eqref{eq:slow-growth}, there is some $1\le j\le q^{24}$
such that
\[
 |(j+1)m'(V-V)|\le2|jm'(V-V)|.
\]
Taking $T'=jm'(V-V)$ and $X'=V-v_0$ with $v_0\in V$,
we obtain $X'\subseteq T'$ and
\[
 |X'|\ge \exp(-R-C_*q^{21})L,\qquad
 |T'+m'(X'-X')|\le2|T'|.
\]
This proves the lemma.
\end{proof}

\subsection{Proof of Proposition~\ref{prop:local-domination}}

We use the common-translates argument of Kelley and
Meka~\cite{KM}, as presented by Bloom and Sisask~\cite{BS}.
The idea is to write a translate of the convolution as a
sum of products in which the two variables of translation
occur separately. If the convolution is large on sufficiently
many differences, we shall find two sets $A_1,A_2$ such
that it is large on the differences of most pairs in
$A_1\times A_2$. Lemma~\ref{lem:translated-differences}
will then allow us to use the density bound
\eqref{eq:local-density}.

\begin{proof}
Fix $X\subseteq T$ as in the statement of the proposition
and choose $B$ as in Lemma~\ref{lem:translated-differences}.
Since $B$ is symmetric and contains zero, by
\eqref{eq:choice-B}, \eqref{eq:enlargements} and
\eqref{eq:triple-interval}
we have
\begin{equation}\label{eq:local-buffer}
 T+8B\subseteq T^+,\qquad F-B\subseteq T^+\cap 3I.
\end{equation}
Put $V=T^+\cap 3I$. We may assume that $V$ is nonempty,
since otherwise $F$ is empty.

Fix $z\in\Z$ and set
\[
 G(h)=(\chi_F*\chi_{Q\cap I})(z+h),\qquad
 H(h)=(\chi_{T^+}*\chi_{Q\cap I})(z+h).
\]
We shall first prove that
\begin{equation}\label{eq:local-averaged-difference}
 \frac1{|B|^2}\sum_{b,c\in B}
 \big(G(b-c)-16\alpha H(b-c)\big)_+
 \le17\exp(-q)|V|.
\end{equation}
To compare $G(b-c)$ with a single threshold for all pairs
$(b,c)$, take $h_0\in B-B$ at which $H$ attains its
minimum on $B-B$, and put
\[
 a=\max\{\exp(-q)|V|,\alpha H(h_0)\}.
\]
It suffices to show that
\begin{equation}\label{eq:local-pairs}
 |\{(b,c)\in B\times B:G(b-c)>16a\}|
 \le\exp(-q)|B|^2.
\end{equation}
Indeed, on this set we have $G\le |F|\le |V|$, while on
its complement the positive part in
\eqref{eq:local-averaged-difference} is at most
$16\exp(-q)|V|$.

Suppose that \eqref{eq:local-pairs} fails and let
$S=\{h\in B-B:G(h)>2a\}$. To give greater weight to the
pairs for which $G(b-c)$ is large, we multiply by the
$q$th power of $G(b-c)/|V|$. We obtain
\begin{equation}\label{eq:signed-average}
\begin{split}
 &\frac1{|B|^2}\sum_{b,c\in B}
 \left(\chi_S(b-c)-\frac78\right)
 \left(\frac{G(b-c)}{|V|}\right)^q\\
 &\qquad>\frac{\exp(-q)}8\left(\frac{16a}{|V|}\right)^q
         -\frac78\left(\frac{2a}{|V|}\right)^q
 \ge \exp(-q^2).
\end{split}
\end{equation}
In fact, each pair with $G(b-c)>16a$ contributes more
than $(16a/|V|)^q/8$ to the sum, and a negative summand
can occur only when $G(b-c)\le2a$. For the last inequality
we used $a/|V|\ge\exp(-q)$ and
$(16/\exp(1))^q-7\cdot2^q\ge8$ for $q\ge4$.

Writing the first variable in the convolution as $v+b$,
we have
\begin{equation}\label{eq:local-common-translates}
 G(b-c)=\sum_{v\in V}\chi_F(v+b)\chi_{Q\cap I}(z-v-c).
\end{equation}
Here we used the fact that $v+b\in F$ implies $v\in V$
by \eqref{eq:local-buffer}. For each
$\boldsymbol v=(v_1,\ldots,v_q)\in V^q$, let
\[
 A_1=B\cap\bigcap_{j=1}^q(F-v_j),\qquad
 A_2=B\cap\bigcap_{j=1}^q\big(z-v_j-(Q\cap I)\big).
\]
By \eqref{eq:local-common-translates}, for fixed $b,c\in B$
the number of tuples for which $b\in A_1$ and $c\in A_2$
is $G(b-c)^q$. Thus the left-hand side of
\eqref{eq:signed-average} is the average over $V^q$ of
\[
 \frac1{|B|^2}\sum_{a_1\in A_1}\sum_{a_2\in A_2}
 \left(\chi_S(a_1-a_2)-\frac78\right).
\]
For some tuple this expression exceeds $\exp(-q^2)$.
Fixing the corresponding sets $A_1,A_2$, we conclude that
\[
 |A_1|,\ |A_2|\ge\exp(-q^2)|B|,\qquad
 \frac1{|A_1||A_2|}\sum_{a_1\in A_1}\sum_{a_2\in A_2}
                  \chi_S(a_1-a_2)>\frac78.
\]
Indeed, the signed sum exceeds $\exp(-q^2)|B|^2$ and is
at most $|A_1||A_2|$, while $|A_i|\le |B|$ for $i=1,2$.

We can therefore apply Lemma~\ref{lem:translated-differences}
with these sets. We obtain $T'\in\mathcal T(R+C_*q^{21},m',L)$
contained in $4B$. By \eqref{eq:translated-differences}
and the definition of $S$, for every $t\in T'$ we have
\begin{equation}\label{eq:local-large-average}
 \frac1{|A_1||A_2|}\sum_{a_1\in A_1}\sum_{a_2\in A_2}
                       G(a_1-a_2+t)>a.
\end{equation}

On the other hand, let $h\in B-B$ and $y\in Q\cap I$.
Since every translate of $T'$ belongs to the same family,
\eqref{eq:local-density} gives
\[
 \frac1{|T'|}\sum_{t\in T'}\chi_F(z+h+t-y)
 =\frac{|F\cap(z+h-y+T')|}{|T'|}\le\alpha.
\]
If $z+h+t-y\in F$ for some $t\in T'$, then
\[
 z+h_0-y\in F+h_0-h-t\subseteq T+8B\subseteq T^+,
\]
since $h_0,h\in 2B$ and $t\in4B$. Summing over $y\in Q\cap I$,
we obtain
\[
 \frac1{|T'|}\sum_{t\in T'}G(h+t)
 \le\alpha\sum_{y\in Q\cap I}\chi_{T^+}(z+h_0-y)
 =\alpha H(h_0)\le a.
\]
Taking $h=a_1-a_2$ and averaging over $A_1\times A_2$
contradicts the average of \eqref{eq:local-large-average}
over $T'$. This proves \eqref{eq:local-pairs} and hence
\eqref{eq:local-averaged-difference}.

Finally, \eqref{eq:local-averaged-difference} holds for
every $z\in\Z$ with the same $B$ and $V$. We sum this
estimate over $z\in I+I-(B-B)$. This set has cardinality
at most $4L$, since $I+I$ is an interval of length
$2L-1$ and $|b-c|\le2L/100$ for $b,c\in B$.
For each fixed pair $(b,c)$, the points $z=2x-b+c$,
$x\in I$, belong to this set and are distinct by
the injectivity of $x\mapsto 2x$ on $\Z$. For these
values of $z$, we have $z+b-c=2x$, so the two convolutions
in \eqref{eq:local-averaged-difference} are
$L\Gamma^I_{F,Q}(x)$ and $L\Gamma^I_{T^+,Q}(x)$,
respectively. By nonnegativity, retaining just these terms
for each pair gives
\[
 L\sum_{x\in I}\big(\Gamma^I_{F,Q}(x)
             -16\alpha\,\Gamma^I_{T^+,Q}(x)\big)_+
 \le 68L\exp(-q)|V|.
\]
Recalling that $V=T^+\cap 3I$ concludes the proof.
\end{proof}

\section{A maximal estimate for a fixed set}
\label{sec:fixed-translate}

In applying Proposition~\ref{prop:local-domination}, we shall
encounter the same set $T$ for several intervals $I$.
For a fixed interval $I$ such that $|Q\cap I|\le b|I|$,
by \eqref{eq:local-convolution} we have
\[
 \sum_{x\in I}\Gamma^I_{T^+,Q}(x)
 =\frac1{|I|}\sum_{z\in Q\cap I}\sum_{x\in I}\chi_{T^+}(2x-z)
 \le b|T^+|,
\]
since $x\mapsto 2x-z$ is injective for each $z\in\Z$.
In the following proposition we obtain a similar estimate
when the interval $I$ varies with $x$. To this end we
shall use the fact that if $2x-z\in T^+$, then $2x-z'$
belongs to $T^{++}$ whenever $z$ and $z'$ are in the same
translate of $X$. This will allow us to use the same change
of variables for several intervals at once.

\begin{proposition}\label{prop:fixed-translate}
Let $I_*\in\mathcal D$, $R\ge1$ and let $m\ge2$ be an integer.
Let $T\in\mathcal T(R,m,|I_*|)$ and fix $X\subseteq T$
satisfying \eqref{eq:sumset-conditions} with $L=|I_*|$.
Let $T^+$ and $T^{++}$ be as in \eqref{eq:enlargements}
for any integer $1\le d<m$.
Given a finite set $Q\subseteq\Z$ and $0<b\le1$, set
\[
 \mathcal A_b:=\{I\in\mathcal D:I\subseteq I_*,\ |Q\cap I|\le b|I|\}.
\]
Then for an absolute constant $C>0$, independent of $m$ and $d$,
\begin{equation}\label{eq:fixed-translate-maximal}
 \sum_{x\in I_*}\max_{\substack{I\in\mathcal A_b\\x\in I}}
 \Gamma^I_{T^+,Q}(x)\le CR^2b|T|,
\end{equation}
where the maximum over an empty family is taken to be zero.
\end{proposition}

\subsection{Averaging over translates of \texorpdfstring{$X$}{X}}

Let $I_*,T,X$ and $Q$ be as in Proposition~\ref{prop:fixed-translate}.
An interval of length $|I_*|$ containing $T$ need not be
$I_*$. Setting $V=I_*-X$, we have
\begin{equation}\label{eq:translate-cardinality}
 |V|\le2|I_*|-1,\qquad
 |T|\ge |X|\ge \exp(-R)|I_*|.
\end{equation}
Indeed, the difference of two intervals of length $|I_*|$
is an interval of length $2|I_*|-1$.

For each $v\in V$, let $Q_v=Q\cap I_*\cap(v+X)$.
Given $z\in Q\cap I_*$, we have $z\in Q_v$ precisely for
$v\in z-X$. Since there are $|X|$ such values of $v$, it
follows that
\begin{equation}\label{eq:translate-average}
 \chi_{Q\cap I_*}=\frac1{|X|}\sum_{v\in V}\chi_{Q_v}.
\end{equation}
For $I\in\mathcal D$ contained in $I_*$ we claim that
\begin{equation}\label{eq:translate-support}
 \left|\left\{x\in I:
 \max_{\substack{K\in\mathcal D\\x\in K\subseteq I}}
 \Gamma^K_{T^+,Q_v}(x)>0\right\}\right|
 \le |T^{++}\cap 3I|,\qquad v\in V.
\end{equation}
If $Q_v\cap I=\varnothing$, the assertion is immediate.
Otherwise, fix $z'\in Q_v\cap I$. For every $x$ in the set
on the left-hand side there exist $K\subseteq I$ and
$z\in Q_v\cap K$ such that $2x-z\in T^+$. Since
$z-z'\in X-X$, we obtain
\[
 2x-z'=(2x-z)+(z-z')\in T^++(X-X)=T^{++}.
\]
Moreover, $2x-z'\in3I$ by \eqref{eq:triple-interval}.
The point $z'$ was fixed independently of $x$ and $K$,
so the injectivity of $x\mapsto2x-z'$ gives
\eqref{eq:translate-support}.

\subsection{Proof of Proposition~\ref{prop:fixed-translate}}

\begin{proof}
For $x\in I_*$ and $v\in V$, set
\[
 F_v(x):=\max_{\substack{I\in\mathcal A_b\\x\in I}}
           \Gamma^I_{T^+,Q_v}(x),\qquad
 p(x):=\max_{\substack{I\in\mathcal A_b\\x\in I}}
           \frac{|T^{++}\cap 3I|}{|I|}.
\]
By \eqref{eq:translate-average}, the maximum in
\eqref{eq:fixed-translate-maximal} is bounded by
$|X|^{-1}\sum_{v\in V}F_v(x)$. Estimating each $F_v$
by $b$ would introduce the factor $|V|/|X|$, for which
\eqref{eq:translate-cardinality} gives the bound $2\exp(R)$.
To obtain a bound polynomial in $R$, we first estimate
the sum of the distribution functions of the $F_v$.

Fix $h>0$ and $v\in V$, and let $\mathcal J_v$
consist of the maximal intervals $I\in\mathcal A_b$ for which
$|Q_v\cap I|>h|I|$. These intervals are pairwise disjoint.
Moreover, if $F_v(x)>h$, then, for some $K\in\mathcal A_b$
containing $x$,
\[
 h<\Gamma^K_{T^+,Q_v}(x)\le\frac{|Q_v\cap K|}{|K|}.
\]
Hence $K\subseteq I$ for some $I\in\mathcal J_v$. Applying
\eqref{eq:translate-support} on each such $I$, we obtain
\begin{align*}
 h|\{x\in I_*:F_v(x)>h\}|
 &\le h\sum_{I\in\mathcal J_v}|T^{++}\cap 3I|\\
 &\le\sum_{I\in\mathcal J_v}|Q_v\cap I|\,
                 \frac{|T^{++}\cap 3I|}{|I|}
 \le\sum_{z\in Q_v}p(z).
\end{align*}
In the last inequality we used disjointness and the fact
that $I\in\mathcal A_b$. Summing over $v$ and using
\eqref{eq:translate-average} once more gives
\begin{equation}\label{eq:translate-distribution}
 \frac h{|X|}\sum_{v\in V}|\{x\in I_*:F_v(x)>h\}|
 \le\sum_{z\in Q\cap I_*}p(z).
\end{equation}

The restriction to $\mathcal A_b$ in the definition of $p$
allows us to recover the factor $b$. Indeed, for each $s>0$,
the set $\{x\in I_*:p(x)>s\}$ is the disjoint union of
the maximal intervals $I\in\mathcal A_b$ satisfying
$|T^{++}\cap 3I|>s|I|$. Since $|Q\cap I|\le b|I|$ on
each of these intervals, we have
\[
 |\{z\in Q\cap I_*:p(z)>s\}|
 \le b|\{x\in I_*:p(x)>s\}|.
\]
Integrating in $s$ and using \eqref{eq:triple-maximal}, we obtain
\[
 \sum_{z\in Q\cap I_*}p(z)
 \le b\sum_{x\in I_*}p(x)
 \le 4b\sum_{x\in I_*}M_\Z^{\rm HL}\chi_{T^{++}}(x).
\]
Since $M_\Z^{\rm HL}\chi_{T^{++}}$ takes values in $[0,1]$,
by \eqref{eq:scalar-maximal} we have
\[
 \sum_{x\in I_*} M_\Z^{\rm HL}\chi_{T^{++}}(x)
 \le e^{-R}|I_*|+3|T^{++}|\int_{e^{-R}}^1\frac{\dt}{t}
 \le CR|T|,
\]
where the last inequality follows from
\eqref{eq:translate-cardinality}, $|T^{++}|\le2|T|$ and $R\ge1$.

Finally, $F_v\le b$ for each $v\in V$. In integrating
the distribution functions of the $F_v$, we use
\eqref{eq:translate-distribution} together with the preceding
estimates for $be^{-2R}<h<b$. For $0<h\le be^{-2R}$, we
use the bound $|I_*|$ for each distribution function.
The length of this last interval of integration compensates
for both factors $|V|/|X|$ and $|I_*|/|T|$ in
\eqref{eq:translate-cardinality}. Indeed, we obtain
\begin{align*}
 \sum_{x\in I_*}\max_{\substack{I\in\mathcal A_b\\x\in I}}
       \Gamma^I_{T^+,Q}(x)
 &\le\frac1{|X|}\sum_{v\in V}\sum_{x\in I_*}F_v(x)\\*
 &\le be^{-2R}\frac{|V|}{|X|}|I_*|
       +CRb|T|\int_{be^{-2R}}^{b}\frac{\rd h}{h}\\*
 &\le 2be^{-R}|I_*|+CR^2b|T|
 \le CR^2b|T|,
\end{align*}
where we used \eqref{eq:translate-cardinality} in the last
line. This completes the proof.
\end{proof}

\section{Proof of Theorem~\ref{thm:MZ_log}}\label{sec:distribution}

Given finite sets $P,Q\subseteq\Z$ and
$0<\lambda\le1$, put $E=E_\lambda^\Z(P,Q)$ and
$\cL=\log(2/\lambda)$. By Section~\ref{sec:strategy},
we may assume that $\lambda$ is sufficiently small and that
\[
 0<\frac{\lambda}{3}|E|\le|P|\le|Q|<|E|.
\]
Choose the interval $J$ and its family $\mathcal D$ of
triadic subintervals as in Lemma~\ref{lem:prelim_localized}.
By Proposition~\ref{prop:selection} we obtain a family $\cS$
for which the set $W_0$ in \eqref{eq:selection-level-set}
has cardinality at least $|E|/4$. For each $x\in W_0$ choose
$I(x)\in\cS$ such that $x\in I(x)^\circ$ and
$\Gamma^{I(x)}_{P\cap I(x),Q}(x)\ge c_1\lambda$.

We shall integrate over a subset $W$ of $W_0$ of cardinality
at least $|E|/8$. The choice of this subset will be made
below when we estimate the errors in
Proposition~\ref{prop:local-domination}. For any such $W$
the integral with respect to counting measure
\begin{equation}\label{eq:main-integral}
 \mathcal I:=\sum_{x\in W}\Gamma^{I(x)}_{P\cap I(x),Q}(x)
\end{equation}
satisfies
\begin{equation}\label{eq:main-lower}
 \mathcal I\ge c_1\lambda|W|\ge\frac{c_1}{8}\lambda|E|.
\end{equation}
We shall show that we can choose $W$ so that
\begin{equation}\label{eq:main-upper}
 \mathcal I\le C\cL^{46}\frac{|P||Q|}{|E|}
                 +C\lambda^2|E|.
\end{equation}

One of the factors in the first term on the right-hand
side is already available. Indeed, by
\eqref{eq:selection-density},
\begin{equation}\label{eq:second-density}
 \frac{|Q\cap I|}{|I|}\le b:=\min\left\{1,100\frac{|Q|}{|E|}\right\},
 \qquad I\in\cS.
\end{equation}
To obtain the factor $|P|$, we shall apply
Proposition~\ref{prop:local-domination} to subsets of
$P\cap I$. We first explain how to choose these subsets.

\subsection{Density decomposition of the first input}

In all applications of Proposition~\ref{prop:local-domination}
we take
\begin{equation}\label{eq:choice-q}
 q=\lceil20\cL\rceil.
\end{equation}
We may assume that $q$ is sufficiently large, by taking
$\lambda$ small. The factor $\exp(-q)$ will compensate for
the factor $\lambda^{-11}$ in \eqref{eq:selection-weight}.

We first describe the choice of densities. Given $I\in\cS$,
we can use $J$ as a containing interval for $P\cap I$.
If $P\cap I$ has density at most $u$ on all the sets
in \eqref{eq:local-density} corresponding to $T=J$, then,
apart from the error in \eqref{eq:local-domination}, its
contribution can be estimated using
\[
 16u\,\Gamma^I_{J^+,Q}(x)
 \le16u\,\frac{|Q\cap I|}{|I|}\le16ub.
\]
If the density is larger on some set $T$, we shall consider
separately the points of $P$ in $T$, using the proposition
again with this containing set and a larger density.

At each application the number of summands in
\eqref{eq:sumset-conditions} is divided by $q^{100}$.
To keep the logarithm of the initial number of summands
bounded by a constant times $q$, we increase the density
by a factor of $q$ each time. More precisely, put
\begin{equation}\label{eq:density-levels}
 \rho=q,\qquad
 S=\left\lceil\frac{\log(3/\lambda)}{\log q}\right\rceil,\qquad
 u_s=\rho^s\frac{|P|}{|E|},\quad 0\le s\le S.
\end{equation}
Since $\rho^S\ge3/\lambda$, we have $u_S\ge1$ by
\eqref{eq:working-range}. For these densities take
\begin{equation}\label{eq:density-parameters}
 m_s=q^{100(S+1-s)},\qquad R_s=\log(2m_0)+sC_*q^{21},
 \qquad 0\le s\le S,
\end{equation}
where $C_*$ is as in Proposition~\ref{prop:local-domination}.

We verify that the parameters in \eqref{eq:density-parameters}
satisfy all the restrictions in that proposition. By
\eqref{eq:choice-q} and \eqref{eq:density-levels},
\[
 \log m_s\le \log m_0=100(S+1)\log q
 \le100\big(\log(3/\lambda)+2\log q\big)\le200q
\]
for $q$ sufficiently large. Thus $R_0\le Cq$. Since
$S\le Cq$, \eqref{eq:density-parameters} gives
\begin{equation}\label{eq:complexity-bound}
 1\le R_s\le Cq^{22}\le q^{23},
\end{equation}
increasing the absolute lower bound on $q$ if necessary.
Moreover, for $0\le s<S$,
\begin{equation}\label{eq:successive-levels}
 m_s=q^{100}m_{s+1},\qquad R_{s+1}=R_s+C_*q^{21}.
\end{equation}
Thus we can take $m=m_s$, $m'=m_{s+1}$ and $R=R_s$ in
\eqref{eq:local-parameters}. In forming the enlargements
\eqref{eq:enlargements} at density $u_s$, we always take
$d=q^{90}m_{s+1}$, as in \eqref{eq:choice-enlargement}.

For $s=0$ we have $J\in\mathcal T(R_0,m_0,|J|)$. Indeed,
take a subinterval $X$ of $J$ of length
$\lfloor |J|/(2m_0)\rfloor+1$. Then
\[
 |X|\ge\frac{|J|}{2m_0}=\exp(-R_0)|J|,\qquad
 |J+m_0(X-X)|=|J|+2m_0(|X|-1)\le2|J|.
\]
These estimates also hold when $X$ is a singleton. We fix
this choice of $X$ in defining $J^+$.

Fix $1\le s\le S$. We consider the sets $T$ meeting $P$
that belong to $\mathcal T(R_s,m_s,L)$ for at least one of the
lengths $L=1,3,\ldots,|J|$ of the triadic intervals in
$\mathcal D$. There are only finitely many such sets.
Indeed, each is contained in an interval of length at most
$|J|$ meeting the finite set $P$. For each of these $T$, let
\[
 L(T):=\max\{3^j:j\in\N_0,\ 3^j\le|J|,\ T\in\mathcal T(R_s,m_s,3^j)\}
\]
and fix $X\subseteq T$ satisfying \eqref{eq:sumset-conditions}
with $R=R_s$, $m=m_s$ and $L=L(T)$. Both $L(T)$ and $X$
are chosen separately for each $s$. When $s<S$, the
enlargements of $T$ at this density refer to this choice
of $X$.

We wish to select sets on which the density of $P$ exceeds
$u_s$, counting a point of $P$ only once in estimating
the sum of their cardinalities. The order in which the
sets are considered is important. For an interval of
length $L$ we can use $T$ as the containing set in
Proposition~\ref{prop:local-domination} provided $L(T)\ge L$.
This is where we use the construction of short
differences in \eqref{eq:short-differences}, which applies
at every length up to $L(T)$.

Consider the sets $T$ in decreasing order of $L(T)$,
settling ties in any fixed order. If $U$ is the union of
the sets already selected, we select $T$ precisely when
\[
 |(P\cap T)\setminus U|>u_s|T|.
\]
Denote the family so obtained by $\cF_s$ and put
\[
 U_s(L):=\bigcup_{\substack{T\in\cF_s\\L(T)\ge L}}T.
\]
Since the sets of newly covered points of $P$ are pairwise
disjoint, we have
\begin{equation}\label{eq:density-sum}
 u_s\sum_{T\in\cF_s}|T|\le|P|.
\end{equation}
Moreover, for each length $L$ occurring in $\mathcal D$,
\begin{equation}\label{eq:density-complement}
 |(P\setminus U_s(L))\cap T'|\le u_s|T'|,
 \qquad T'\in\mathcal T(R_s,m_s,L).
\end{equation}
This is immediate if $P\cap T'=\varnothing$. Otherwise
$L(T')\ge L$. If $T'$ was selected, then $T'\subseteq U_s(L)$.
If $T'$ was omitted, let $U$ be the union of the sets
already selected when we considered $T'$. Each of these
sets $T$ satisfies $L(T)\ge L(T')\ge L$, so $U\subseteq U_s(L)$.
It follows that
\[
 |(P\setminus U_s(L))\cap T'|\le |(P\cap T')\setminus U|
 \le u_s|T'|,
\]
which proves \eqref{eq:density-complement}.

For $s=0$ set $\cF_0=\{J\}$, $L(J)=|J|$ and $U_0(L)=J$
for all these lengths. Since $u_S\ge1$, we have
$\cF_S=\varnothing$ and $U_S(L)=\varnothing$.

We now fix $I\in\cS$ and put $L=|I|$. The sets $U_s(L)$
need not be nested in $s$. Nevertheless,
each point of $P\cap I$ belongs to
$U_s(L)\setminus U_{s+1}(L)$ for at least one $0\le s<S$.
Indeed, one can take the largest $s$ for which the point
belongs to $U_s(L)$. Consequently, we have
\begin{equation}\label{eq:first-cover}
 \chi_{P\cap I}\le
 \sum_{s=0}^{S-1}
 \sum_{\substack{T\in\cF_s\\L(T)\ge L}}
 \chi_{(P\cap I\cap T)\setminus U_{s+1}(L)}.
\end{equation}
It suffices to have a covering here, since the functions
in the convolution are nonnegative.

For $T$ in the sum at density $u_s$, write
$F=(P\cap I\cap T)\setminus U_{s+1}(L)$. By
\eqref{eq:density-complement} at $s+1$ we have
\[
 |F\cap T'|\le u_{s+1}|T'|,\qquad
 T'\in\mathcal T(R_{s+1},m_{s+1},L).
\]
Thus, by \eqref{eq:successive-levels}, we may apply
Proposition~\ref{prop:local-domination} with $R=R_s$,
$m=m_s$, $m'=m_{s+1}$, $L_*=L(T)$ and $\alpha=u_{s+1}$.
In particular, summing
over any $A\subseteq I$ and using \eqref{eq:local-domination}
to estimate the sum of the positive parts, we obtain
\begin{equation}\label{eq:density-local}
 \sum_{x\in A}\Gamma^I_{F,Q}(x)
 \le16u_{s+1}\sum_{x\in A}\Gamma^I_{T^+,Q}(x)
       +C\exp(-q)|T^+\cap 3I|.
\end{equation}

\subsection{Choice of the set of integration}

The error in \eqref{eq:density-local} is independent of
$A$. We wish to sum these errors first over the sets $T$
and then over the intervals $I$. For this purpose, put
\[
 G=\sum_{s=1}^{S-1}\sum_{T\in\cF_s}\chi_{T^+}.
\]
We have left out $s=0$ since the corresponding error is
already bounded by $C\exp(-q)|I|$. By
\eqref{eq:sumset-conditions} and \eqref{eq:density-sum},
\begin{equation}\label{eq:enlargements-sum}
 \sum_{y\in\Z}G(y)
 \le2\sum_{s=1}^{S-1}\frac{|P|}{u_s}
 =2|E|\sum_{s=1}^{S-1}q^{-s}\le\frac{2|E|}{q-1}\le2|E|.
\end{equation}
With the usual convention for empty sums this also holds
when $S=1$.

We can now specify the set $W$ in \eqref{eq:main-integral}.
Let
\[
 W=\{x\in W_0:M_\Z^{\rm HL}G(x)\le 100\}.
\]
By \eqref{eq:scalar-maximal} and \eqref{eq:enlargements-sum},
we have $|W_0\setminus W|\le6|E|/100$. Thus $|W|\ge |E|/8$
and \eqref{eq:main-lower} holds. Moreover, if $I\in\cS$
meets $W$, taking $x\in I\cap W$ and using
\eqref{eq:triple-maximal}, we obtain
\[
 \sum_{s=1}^{S-1}\sum_{T\in\cF_s}|T^+\cap 3I|
 =\sum_{y\in3I}G(y)\le4|I|M_\Z^{\rm HL}G(x)\le400|I|.
\]
Consequently, including the term at $s=0$, the sum of
the errors in \eqref{eq:density-local} for the intervals
meeting $W$ is at most
\begin{equation}\label{eq:all-errors}
 C\exp(-q)\sum_{I\in\cS}|I|
 \le C\exp(-q)\lambda^{-11}|E|\le C\lambda^2|E|,
\end{equation}
where we used \eqref{eq:selection-weight} and
$\exp(-q)\le(\lambda/2)^{20}$.

\subsection{The upper bound for the integral}

\begin{proof}[Completion of the proof of Theorem~\ref{thm:MZ_log}]
For $I\in\cS$, let $W_I=\{x\in W:I(x)=I\}$. These sets
are pairwise disjoint and $W_I\subseteq I$. We can write
\eqref{eq:main-integral} as
\[
 \mathcal I=\sum_{I\in\cS}\sum_{x\in W_I}
                  \Gamma^I_{P\cap I,Q}(x).
\]
For each $I$ with $W_I\ne\varnothing$, we use
\eqref{eq:first-cover}, omitting all terms for which
$I\cap T=\varnothing$, since these vanish. We apply
\eqref{eq:density-local} to the remaining terms with $A=W_I$.
In view of \eqref{eq:all-errors}, it remains
to estimate the first term on the right-hand side of
\eqref{eq:density-local} summed over $I$, $T$ and $s$.

For $s=0$ we have $T=J$ and $\Gamma^I_{J^+,Q}(x)\le b$
by \eqref{eq:second-density}. Hence the sum at this
density is bounded by
\[
 16u_1b|W|\le16\rho b|P|,
\]
since $|W|\le|E|$. For $1\le s<S$, fix $T\in\cF_s$.
In \eqref{eq:first-cover} we need only consider intervals
$I$ with $|I|\le L(T)$ and $I\cap T\ne\varnothing$.
By definition, $T$ is contained in an interval of $L(T)$
consecutive integers. Even if this interval extends outside
$J$, it meets at most two members of the partition of $J$
into triadic intervals of length $L(T)$. Since each $I$
under consideration meets $T$ and has length at most $L(T)$,
it is contained in one of these at most two intervals.

Let $I_*$ be one of them. Since $|I_*|=L(T)$, the set $T$
and the subset $X$ fixed above satisfy the hypotheses of
Proposition~\ref{prop:fixed-translate} with $R=R_s$,
$m=m_s$ and $d=q^{90}m_{s+1}<m_s$.
By the disjointness of the $W_I$, \eqref{eq:second-density}
and \eqref{eq:fixed-translate-maximal}, we have
\begin{align*}
 \sum_{\substack{I\in\cS\\I\subseteq I_*}}
 \sum_{x\in W_I}\Gamma^I_{T^+,Q}(x)
 &\le\sum_{x\in I_*}\max_{\substack{I\in\mathcal A_b\\x\in I}}
                   \Gamma^I_{T^+,Q}(x)\\*
 &\le CR_s^2 b|T|,
\end{align*}
where $\mathcal A_b$ is the family in that proposition.
Multiplying by $16u_{s+1}$, adding the estimates for the
at most two intervals $I_*$, summing over $T\in\cF_s$
and using \eqref{eq:density-sum},
we see that the contribution at this density is at most
\[
 CR_s^2 b u_{s+1}\sum_{T\in\cF_s}|T|
 \le CR_s^2 \rho b|P|.
\]
In particular, the ratio $\rho$ occurs only once, since
we have a separate cardinality estimate at each density.
Adding the estimates and recalling \eqref{eq:all-errors}
gives
\begin{equation}\label{eq:integral-sum}
 \mathcal I\le C\rho b|P|\sum_{s=0}^{S-1}R_s^2
                +C\lambda^2|E|.
\end{equation}

By \eqref{eq:density-levels}, \eqref{eq:complexity-bound}
and $S\le Cq$, we have
\[
 \rho\sum_{s=0}^{S-1}R_s^2\le CqS q^{44}\le Cq^{46}
 \le C\cL^{46}.
\]
Using this estimate and $b\le100|Q|/|E|$ in
\eqref{eq:integral-sum} gives \eqref{eq:main-upper}.

Finally, choose $\lambda$ sufficiently small so that the
last term in \eqref{eq:main-upper} is at most
$c_1\lambda|E|/16$. Combining \eqref{eq:main-lower} and
\eqref{eq:main-upper} and multiplying by $|E|/\lambda$,
we obtain
\[
 |E|^2\le C\lambda^{-1}\cL^{46}|P||Q|.
\]
Taking square roots proves \eqref{eq:MZ_log}. 
\end{proof}

\section{Endpoint behavior}\label{sec:endpoints}

We return to the bilinear maximal operator on $\R$.
The proof of Theorem~\ref{thm:mixed_endpoints} is based
on the fact that $M(\chi_A,\chi_B)$ can exceed $|A|/32$
on most of $[0,1)$ even when $|B|$ is arbitrarily small.

\begin{proposition}\label{prop:endpoint-sets}
For every positive integer $s$ there exist sets
$A_s,B_s\subseteq[0,1)$, each a finite union of half-open
dyadic intervals, with
$|A_s|>0$ and $|B_s|=2^{-s}$, such that
\begin{equation}\label{eq:endpoint-level}
 \left|\left\{x\in[0,1):\,
 M(\chi_{A_s},\chi_{B_s})(x)>\frac{|A_s|}{32}\right\}\right|
 \ge 1-2^{-s}.
\end{equation}
\end{proposition}

\begin{proof}[Proof of Theorem~\ref{thm:mixed_endpoints}]
Fix $1\le q<\infty$ and suppose that $M$ is of restricted
weak type $(1,q,q/(q+1))$. Applying this estimate to the
sets in Proposition~\ref{prop:endpoint-sets} with
$\lambda=|A_s|/32$ and using \eqref{eq:endpoint-level},
we obtain
\[
 \frac{|A_s|}{32}(1-2^{-s})^{1+1/q}
 \le C_q|A_s||B_s|^{1/q}=C_q|A_s|\,2^{-s/q}.
\]
Dividing by $|A_s|$ and letting $s$ tend to infinity gives
a contradiction. The other assertion follows by symmetry,
since the change of variable $y\mapsto-y$ in \eqref{eq:BMF}
interchanges the two functions.
\end{proof}

By \eqref{eq:endpoint-level}, the complement in $[0,1)$
of the level set in that estimate has measure at most
$2^{-s}$. The summability of these bounds allows us to
combine the examples into a single pair of functions.

\begin{corollary}\label{cor:endpoint-divergence}
There exist nonnegative functions $f\in L^1(\R)$ and
$g\in\bigcap_{1\le q<\infty}L^q(\R)$, both supported in
$[0,1]$, such that
\[
 M(f,g)(x)=\infty\qquad\text{for almost every }x\in[0,1].
\]
\end{corollary}

\begin{proof}
With the sets of Proposition~\ref{prop:endpoint-sets}, let
\[
 f:=\sum_{s=1}^\infty\frac{\chi_{A_s}}{s^2|A_s|},
 \qquad
 g:=\sum_{s=1}^\infty s^3\chi_{B_s}.
\]
By the triangle inequality for the partial sums and
monotone convergence,
\[
 \|f\|_1=\sum_{s=1}^\infty\frac1{s^2}<\infty,\qquad
 \|g\|_q\le\sum_{s=1}^\infty s^3\,2^{-s/q}<\infty
 \quad(1\le q<\infty).
\]
Both series therefore converge almost everywhere. We may
set each function equal to zero where its defining series
diverges. This leaves every integral in \eqref{eq:BMF}
unchanged, since for each fixed $x$ the maps $y\mapsto x\pm y$
preserve sets of measure zero.

Let $E_s$ be the set in \eqref{eq:endpoint-level}. For every
integer $m\ge1$ we have
\[
 \left|\bigcup_{s\ge m}\big([0,1)\setminus E_s\big)\right|
 \le\sum_{s\ge m}2^{-s}=2^{1-m}.
\]
Thus almost every $x\in[0,1]$ belongs to $E_s$ for all
sufficiently large $s$. For each such $s$, retaining only
the $s$-th term of each series in \eqref{eq:BMF} gives
\[
 M(f,g)(x)\ge\frac{s}{|A_s|}M(\chi_{A_s},\chi_{B_s})(x)
 >\frac{s}{32}.
\]
Letting $s$ tend to infinity proves the assertion.
\end{proof}

It remains to prove Proposition~\ref{prop:endpoint-sets}.
Fix a positive integer $s$ and write $A=A_s$ and $B=B_s$.
By a change of variable in \eqref{eq:BMF}, we have
\begin{equation}\label{eq:endpoint-reflection}
 M(\chi_A,\chi_B)(x)=\sup_{r>0}\frac1{2r}
 \int_{x-r}^{x+r}\chi_A(y)\,\chi_B(2x-y)\,\dy.
\end{equation}
We shall first use a probability measure $\mu$ supported
on finitely many points in place of $|A|^{-1}\chi_A(y)\,\dy$.
For most $x\in[0,1)$ we shall find a dyadic interval $J$
containing $x$ such that its leftmost eighth $J_0$ satisfies
\[
 \mu(J_0)=\frac{|J|}{8},\qquad
 2x-y\in B\quad\text{for every }y\in J_0\cap\supp\mu.
\]
Since $J\subseteq[x-|J|,x+|J|]$, taking $r=|J|$ then gives
an average of at least $1/16$ with respect to $\mu$. We
shall obtain $A$ by replacing each atom of $\mu$ by an
interval of length proportional to its weight.

\subsection{Binary digits and the second set}

For $t\in\R$ write
\[
 \operatorname{frac}(t):=t-\lfloor t\rfloor
 =\sum_{j=1}^\infty b_j(t)2^{-j},\qquad b_j(t)\in\{0,1\},
\]
using the terminating expansion at dyadic rationals.
Since $b_j(t)=\lfloor 2^jt\rfloor-2\lfloor 2^{j-1}t\rfloor$,
for integers $j>m\ge0$ and $k\in\Z$ we have
\begin{equation}\label{eq:endpoint-digits}
 b_j(2t)=b_{j+1}(t),\qquad b_j(t-k2^{-m})=b_j(t).
\end{equation}
In particular, if $2^my\in\Z$, the digits of $2x-y$ after
position $m$ are determined by those of $x$ alone.

We shall use this observation at several scales. To each
$x\in[0,1)$ we shall associate a path in a binary tree,
whose successive vertices will determine possible choices
of the interval $J$. At certain vertices where the path
turns to the left, we shall use the digits of $2x$ assigned
to the right subtree to determine whether
$2x-y\in B$ for every $y\in J_0\cap\supp\mu$.

Consider the full binary tree of depth
\[
 n:=8(s+1)2^s.
\]
The root is at level zero, each vertex at a level less
than $n$ has a left and a right child, and the leaves are
at level $n$. We order the vertices by listing first the
root, then all the vertices of the left subtree and finally
all those of the right subtree. Within each subtree we use
the same order.

In this order we assign to each vertex a block of consecutive
binary digits, starting at position one. The block has length
three at each internal vertex and length $s$ at each leaf.
We leave one unused digit immediately after each block,
including the last one. Let $D$ be the total number of
positions, including the unused ones. Thus all the digits
assigned to the left subtree of a vertex precede those
assigned to its right subtree. Also, shifting the positions
in a block one place to the right uses only positions in
that block and the unused position following it.

For each internal vertex $v$ let $m(v)$ be the number of
positions preceding its block and put
\[
 d_v(t):=4b_{m(v)+1}(t)+2b_{m(v)+2}(t)+b_{m(v)+3}(t).
\]
Each $t\in\R$ determines a path from the root to a leaf.
At an internal vertex $v$ the path continues to the left
child if $d_v(t)<4$ and to the right child otherwise.
Denote the resulting leaf by $\ell(t)$. We take $B$ to
consist of the $t\in[0,1)$ for which all $s$ digits of $t$
in the block assigned to $\ell(t)$ are zero.

The first $D$ digits partition $[0,1)$ into $2^D$ half-open
dyadic intervals of length $2^{-D}$, one for each choice of
these digits. Thus prescribing any $k$ of them gives a set
of measure $2^{-k}$. Once the digits at the internal vertices
are fixed, the leaf $\ell(t)$ is determined and exactly a
fraction $2^{-s}$ of the remaining choices give $t\in B$.
Consequently $B$ is a union of dyadic intervals of length
$2^{-D}$ and $|B|=2^{-s}$.

\subsection{The point measure and the reflections}

For $t\in[0,1)$ let $k(t)$ be the position of the last digit
in the block assigned to $\ell(t)$, and let $I(t)$ be the
half-open dyadic interval of length $2^{-k(t)}$ containing
$t$. Every $u\in I(t)$ agrees with $t$ in the first $k(t)$
digits. These include all the digits used to reach $\ell(t)$,
since each internal vertex on the path precedes $\ell(t)$
in our ordering. Thus $\ell(u)=\ell(t)$ and $I(u)=I(t)$.
It follows that the distinct intervals $I(t)$ form a finite
partition $\mathcal P$ of $[0,1)$.

For $I\in\mathcal P$ denote its left endpoint by $y_I$
and put $k_I=k(y_I)$. In particular, $|I|=2^{-k_I}$ and
$2^{k_I}y_I\in\Z$. We define the probability measure
\[
 \mu:=\sum_{I\in\mathcal P}|I|\,\delta_{y_I},\qquad
 \mu([0,1))=\sum_{I\in\mathcal P}|I|=1,
\]
where $\delta_{y_I}$ is the unit point measure at $y_I$.

Fix $x\in[0,1)$. To each internal vertex $v$ on its path
we associate the dyadic interval $J=[a,a+R)$ of length
$R=2^{-m(v)}$ containing $x$. All points of $J$ agree
with $x$ in the first $m(v)$ digits, so their paths pass
through $v$. On the eight consecutive subintervals of $J$
of length $R/8$, the function $d_v$ takes the values
$0,1,\ldots,7$, respectively.

We shall use the vertices $v$ for which $d_v(x)=3$.
In this case $x$ and the points of $J_0:=[a,a+R/8)$
lie in the left half of $J$, while the reflection of $J_0$
about $x$ lies in the right half. Indeed, writing $x=a+Ru$
and $y=a+Rw$ for $y\in J_0$, we have
\[
 \frac38\le u<\frac12,\qquad 0\le w<\frac18,
 \qquad \frac58<2u-w<1.
\]
Thus $2x-y=a+R(2u-w)$ belongs to $J$ and
$d_v(2x-y)\in\{5,6,7\}$.

For $t\in J_0$ we have $d_v(t)=0$, so the path of $t$
continues to the left child of $v$. Since the first $k(t)$
digits include the block of $v$, we have $I(t)\subseteq J_0$.
Thus $J_0$ is a union of members of $\mathcal P$ and
\begin{equation}\label{eq:endpoint-weight}
 \mu(J_0)=\sum_{\substack{I\in\mathcal P\\ I\subseteq J_0}}|I|
 =\frac R8.
\end{equation}

For $I\in\mathcal P$ contained in $J_0$, put $z_I=2x-y_I$.
We have just seen that the path of $y_I$ goes to the left
at $v$ and that of $z_I$ goes to the right. Since $\ell(y_I)$
lies in the left subtree of $v$, every position $j$ assigned
to a vertex in the right subtree of $v$ satisfies $j>k_I$.
This is where we use the ordering of the two subtrees. As $2^{k_I}y_I\in\Z$,
it follows from \eqref{eq:endpoint-digits} that at all
these positions
\begin{equation}\label{eq:endpoint-shift}
 b_j(z_I)=b_j(2x)=b_{j+1}(x).
\end{equation}
In particular, the reflected points $z_I$ all reach the
same leaf and agree in every digit of its block.

More precisely, let $\ell_v(t)$ denote the leaf determined
by the digits of $t$ when the path starts at the right
child of $v$. If this child is a leaf, then it is $\ell_v(t)$
for every $t$. By \eqref{eq:endpoint-shift},
$\ell(z_I)=\ell_v(2x)$, and $z_I\in B$ if and only if all
$s$ digits of $2x$ in the block of $\ell_v(2x)$ are zero.

For each internal vertex $v$ let $E_v$ be the set of all
$x\in[0,1)$ such that the path of $x$ passes through $v$,
$d_v(x)=3$ and the $s$ digits just described are zero.
For $x\in E_v$ we therefore have $2x-y_I\in B$ for every
$I\in\mathcal P$ contained in $J_0$. By \eqref{eq:endpoint-weight},
\[
 \frac1{2R}\int_{[x-R,x+R]}\chi_B(2x-y)\,\rd\mu(y)
 \ge\frac{\mu(J_0)}{2R}=\frac1{16}.
\]

\subsection{The measure of the exceptional set}

Let $E$ be the union of the sets $E_v$ over all internal
vertices $v$. To estimate the measure of $[0,1)\setminus E$,
fix the $n$ successive values of $d_v(x)$ along the path
of $x$. The list determines the path, since each value
specifies whether the path continues to the left or to the
right. Thus prescribing the list is equivalent to fixing
exactly three digits at each of the $n$ internal vertices
of this path. Hence each of the $8^n$ possible lists occurs
on a set of measure $2^{-3n}=8^{-n}$, on which the remaining
digits among the first $D$ are independent and uniformly
distributed.

Suppose that the list contains exactly $k$ occurrences of
$3$. At each corresponding vertex $v$ the path of $x$
continues to the left. Hence the right subtrees of these
$k$ vertices are pairwise disjoint and contain no vertex
of the path. For each of these vertices $v$, the remaining
condition for $x\in E_v$ involves only the digits of $2x$
assigned to the right subtree of $v$. By
\eqref{eq:endpoint-shift}, these are the digits of $x$
in the corresponding positions shifted one place to the
right. The unused digit following each block ensures that
these sets of positions are disjoint from one another and
from the prescribed positions on the path.

Fix also the shifted digits corresponding to the internal
vertices of these right subtrees. This determines one leaf
in each subtree. The $s$ shifted digits at each of these
leaves are still free. Of the $2^{sk}$ choices for these
digits, exactly $(2^s-1)^k$ give $x\notin E$, since each
of the $k$ blocks must contain at least one nonzero digit.
This count is independent of the additional digits we have
fixed. Thus the set of $x$ giving the prescribed list and
lying outside $E$ has measure $8^{-n}(1-2^{-s})^k$.

There are $\binom nk7^{n-k}$ lists with exactly $k$
occurrences of $3$. Recalling that $n=8(s+1)2^s$, we obtain
\begin{equation}\label{eq:endpoint-exceptional}
\begin{split}
 |[0,1)\setminus E|
 &=8^{-n}\sum_{k=0}^n\binom nk7^{n-k}(1-2^{-s})^k\\
 &=\left(1-\frac{2^{-s}}8\right)^n
 \le \exp(-(s+1))\le 2^{-s-1}.
\end{split}
\end{equation}

\subsection{Passage to characteristic functions}

\begin{proof}[Completion of the proof of Proposition~\ref{prop:endpoint-sets}]
Put $\eps=2^{-D-s-1}$ and let
\[
 A:=\bigcup_{I\in\mathcal P}[y_I,y_I+\eps|I|).
\]
Each interval in this union is dyadic, since its length
is $2^{-D-s-1-k_I}$ and its left endpoint is a multiple
of $2^{-k_I}$. Moreover, it is contained in $I$. Thus the
intervals are pairwise disjoint and
\[
 |A|=\eps\sum_{I\in\mathcal P}|I|=\eps.
\]

As $y$ varies in $[y_I,y_I+\eps|I|)$, its reflection
$2x-y$ moves to the left of $2x-y_I$ by less than $\eps$.
We wish to ensure that it stays in the same dyadic interval
of length $2^{-D}$. Since $k_I\le D$, we have $2^Dy_I\in\Z$
and hence
\[
 \operatorname{frac}\bigl(2^D(2x-y_I)\bigr)
 =\operatorname{frac}(2^{D+1}x)
\]
for every $I\in\mathcal P$. Thus the same exceptional set
will suffice for every $I$. Put
\[
 V:=\{x\in[0,1):\,\operatorname{frac}(2^{D+1}x)<2^{-s-1}\}.
\]
The intersection of $V$ with each dyadic interval of length
$2^{-D-1}$ in $[0,1)$ is its initial subinterval of length
$2^{-D-1}2^{-s-1}$. Hence $|V|=2^{-s-1}$.

For $x\in[0,1)\setminus V$, the distance from $2x-y_I$
to the left endpoint of the dyadic interval of length
$2^{-D}$ containing it is at least $2^{-D}2^{-s-1}=\eps$.
Since $B$ is a union of such intervals, it follows that
\[
 2x-y_I\in B\quad\Longrightarrow\quad
 2x-y\in B\quad\text{for all }y\in[y_I,y_I+\eps|I|).
\]

Take $x\in E\setminus V$ and choose $v$ such that $x\in E_v$.
With $R$ and $J_0$ as above, for each $I\in\mathcal P$
contained in $J_0$ we have
$[y_I,y_I+\eps|I|)\subseteq[x-R,x+R]$ and the reflection
of this interval about $x$ is contained in $B$. By
\eqref{eq:endpoint-reflection} and \eqref{eq:endpoint-weight},
\[
 M(\chi_A,\chi_B)(x)
 \ge\frac1{2R}\sum_{\substack{I\in\mathcal P\\ I\subseteq J_0}}
                 \eps|I|
 =\frac{\eps}{16}>\frac{|A|}{32}.
\]
Finally, by \eqref{eq:endpoint-exceptional},
\[
 |E\setminus V|\ge 1-2^{-s-1}-2^{-s-1}=1-2^{-s},
\]
which proves \eqref{eq:endpoint-level}.
\end{proof}

\section{Applications}\label{sec:applications}

We state without proof several consequences of
Theorems~\ref{thm:M_strong_bounds} and~\ref{thm:MZ_log}.
Throughout this section, $1<p_1,p_2\le\infty$ and
$1/p=1/p_1+1/p_2$. Convergence in $L^p$ for $p<1$ is understood
in the usual quasi-norm.

\subsection{Double ergodic averages}

Let $(X,\cB,\mu)$ be a standard probability space and let $T$ be an
invertible measure-preserving transformation of $X$. We do not assume
that $T$ is ergodic. For measurable functions $f_1,f_2$ on $X$, set
$c_n(x):=f_1(T^{-n}x)f_2(T^nx)$, $n\in\Z$, and define
\[
 M_T(f_1,f_2)(x):=\sup_{R\in\N_0}\frac1{2R+1}
                   \sum_{n=-R}^R|c_n(x)|.
\]

Throughout this subsection we assume that
$f_i\in L^{p_i}(\mu)$, $i=1,2$.
Discretizing \eqref{eq:real-strong} gives the corresponding
estimate for $M_\Z$. The maximal inequality below then follows by transference. For the convergence
of the averages we also use Bourgain's double recurrence
theorem~\cite{Bourgain} for bounded functions.

\begin{theorem}\label{thm:app-ergodic}
Uniformly over all such systems, we have
\[
 \|M_T(f_1,f_2)\|_{L^p(\mu)}
 \le C_{p_1,p_2}\|f_1\|_{L^{p_1}(\mu)}\|f_2\|_{L^{p_2}(\mu)}.
\]
The averages
\[
 B_N(x):=\frac1N\sum_{n=1}^N c_n(x)
 \qquad\text{and}\qquad
 \frac1{2N+1}\sum_{n=-N}^N c_n(x)
\]
converge almost everywhere to finite limits and, if $p<\infty$, in
$L^p(\mu)$. Moreover,
$\|\lim_N B_N\|_p\le 3C_{p_1,p_2}\|f_1\|_{p_1}\|f_2\|_{p_2}$.
For bounded inputs both averages converge in every $L^q(\mu)$,
$0<q<\infty$.
\end{theorem}

We combine the maximal inequality with the double return times theorem
of Zorin-Kranich~\cite{ZK} for bounded functions.

\begin{theorem}\label{thm:app-returns}
There exists a set $X_{f_1,f_2}\subseteq X$ of full measure such that
for every $x\in X_{f_1,f_2}$, every invertible probability-preserving
system $(Y,\cC,\nu,S)$ and every $h\in L^\infty(\nu)$, the averages
\[
 \frac1N\sum_{n=1}^N f_1(T^{-n}x)f_2(T^nx)h(S^ny)
\]
converge for $\nu$-almost every $y$.
\end{theorem}

In particular, for every $x\in X_{f_1,f_2}$ the Wiener--Wintner
averages $W_N^\theta(x):=N^{-1}\sum_{n=1}^N e^{2\pi i n\theta}c_n(x)$
converge for every $\theta\in\R$. We have
$\sup_{N,\theta}|W_N^\theta|\le3M_T(f_1,f_2)$, and for each fixed
$\theta$ the convergence holds in $L^p(\mu)$ if $p<\infty$.

For the next result we use the bounded case of Ter\"av\"ainen's
theorem~\cite[Theorem~1.2 and the subsequent remark~(4)]{Teravainen}.

\begin{corollary}\label{cor:app-arithmetic}
Let $w$ be the M\"obius or the Liouville function. On any
probability space with $T$ invertible and measure-preserving,
\[
 \lim_{N\to\infty}\frac1N\sum_{n=1}^N w(n)c_n(x)
 =\lim_{N\to\infty}\frac1{H_N}\sum_{n=1}^N\frac{w(n)c_n(x)}n=0,
 \qquad H_N:=\sum_{n=1}^N\frac1n,
\]
almost everywhere. If $p<\infty$, both limits hold in $L^p(\mu)$.
\end{corollary}

For the rotation $Tx=x+\alpha$ on $\T=\R/\Z$ with normalized
Lebesgue measure and $\alpha\notin\Q$, the unweighted limit is
\[
 \lim_{N\to\infty}\frac1N\sum_{n=1}^N f_1(x-n\alpha)f_2(x+n\alpha)
 =(f_1*f_2)(2x)=\int_\T f_1(t)f_2(2x-t)\,\dt
\]
almost everywhere and, for $p<\infty$, in $L^p(\T)$. For each nonzero integer $a$, the preceding assertions remain valid with $T^a$ in place of $T$. The constants in the estimates are independent of $a$.

\subsection{A logarithmic endpoint on probability spaces}

By transference, Theorem~\ref{thm:MZ_log}
yields, for $A,B\in\cB$ and $0<\lambda\le1$,
\[
 \mu\big\{M_T(\chi_A,\chi_B)>\lambda\big\}
 \le C\lambda^{-1/2}\left(\log\frac2\lambda\right)^{23}
                 \sqrt{\mu(A)\mu(B)}.
\]
This estimate allows us to replace the assumptions
$f_i\in L^{p_i}(\mu)$, $p_i>1$, by a logarithmic
integrability condition on both functions. Let
\[\Phi(t)=t\big(\!\log(e+t)\big)^{52}, \qquad t \geq 0,\]
and denote by $\|\cdot\|_\Phi$ the Luxemburg norm
\[
 \|f\|_\Phi:=\inf\bigg\{b>0:\,\int_X\Phi(|f|/b)\,\rd\mu\le1\bigg\}.
\]

\begin{proposition}\label{prop:app-orlicz}
For $f_1,f_2\in L^\Phi(\mu)=L(\log L)^{52}(\mu)$ we have
\[
 \big\|M_T(f_1,f_2)\big\|_{L^{1/2}(\mu)}
 \le C\|f_1\|_\Phi\|f_2\|_\Phi
\]
with an absolute constant. Both averages in
Theorem~\ref{thm:app-ergodic} converge almost everywhere and in
$L^{1/2}(\mu)$. The conclusion of Theorem~\ref{thm:app-returns}
holds, and both weighted averages in Corollary~\ref{cor:app-arithmetic}
converge to zero almost everywhere and in $L^{1/2}(\mu)$.
The $W_N^\theta$ converge on one set of full measure for every
$\theta$, and in $L^{1/2}(\mu)$
for each fixed $\theta$. Moreover,
$\big\|\sup_{N,\theta}|W_N^\theta|\big\|_{1/2}\le3C\|f_1\|_\Phi\|f_2\|_\Phi$.
\end{proposition}

We make no claim of optimality for the exponent $52$.

For a jointly strictly stationary process $(U_n,V_n)_{n\in\Z}$,
Theorem~\ref{thm:app-ergodic} and Proposition~\ref{prop:app-orlicz}
apply on the path space with $c_n=U_{-n}V_n$. If $U_0\in L^{p_1}$
and $V_0\in L^{p_2}$, the averages of $U_{-n}V_n$ converge almost
surely and, for $p<\infty$, in $L^p$. If $U_0,V_0\in L^\Phi$, they
converge almost surely and in $L^{1/2}$.

\subsection{Centers of arithmetic progressions}

For finite sets $A,B\subseteq\Z$, $x\in\Z$ and
$R\in\N_0$, let
\[
 r_{A,B}(x,R):=\sum_{n=-R}^R\chi_A(x-n) \, \chi_B(x+n).
\]
This counts the ordered pairs $(a,b)\in A\times B$ with
$a+b=2x$ and $|a-b|\le2R$. Theorem~\ref{thm:MZ_log} controls all
radii simultaneously.

\begin{corollary}\label{cor:app-centers}
Let $0<\lambda\le1$. Then
\[
 \left|\left\{x\in\Z:\sup_{R\in\N_0}
 \frac{r_{A,B}(x,R)}{2R+1}>\lambda\right\}\right|
 \le C\lambda^{-1/2}\left(\log\frac2\lambda\right)^{23}\sqrt{|A||B|}.
\]
In particular, suppose that $E\subseteq\Z$ and that for
each $x\in E$ there exists $R_x\in\N_0$ such that
$r_{A,B}(x,R_x)>\lambda(2R_x+1)$. Then
\[
 |A||B|\ge c\,\frac{\lambda|E|^2}{(\log(2/\lambda))^{46}}.
\]
Both assertions hold on $\Z/q\Z$ for every $q\ge1$ with the same
absolute constants. In the sum defining $r_{A,B}$ the arguments are
reduced modulo $q$ and repeated residues are counted with multiplicity.
\end{corollary}

For the cyclic case, consider the transformation $Tx=x+1$
on $\Z/q\Z$ equipped with normalized counting measure.
Multiplying the estimate for characteristic functions
in the preceding subsection by $q$ gives the desired
bound in terms of cardinalities.
Theorem~\ref{thm:app-ergodic} and
Proposition~\ref{prop:app-orlicz} also hold for these
systems with constants independent of $q$.

The estimate for the number of centers in
Corollary~\ref{cor:app-centers} remains valid, up to an
absolute constant, if we omit $n=0$, divide by $2R$ and
take the supremum over $R\ge1$. If $2R<q$, the remaining
progressions have three distinct entries modulo $q$.

On either group $G$, with counting measure, we also have
\[
 \sum_{x\in G}\left(\sup_{R\in\N_0}
       \frac{r_{A,B}(x,R)}{2R+1}\right)^s
 \le \frac{Cs\,2^{s-1/2}\,23!}{(s-1/2)^{24}}\sqrt{|A||B|},
 \qquad s>\frac12.
\]
On both groups the strong and restricted maximal estimates hold
uniformly for shifts $x\pm an$ with any fixed nonzero integer $a$.
They also hold for the supremum over $R$ of the absolute values of
the averages with arbitrary coefficients $|w_{x,R}(n)|\le1$.

\subsection{Differentiation and regularity}

If $f_i\in L^{p_i}_{\rm loc}(\R)$, Theorem~\ref{thm:M_strong_bounds}
yields, for almost every $x\in\R$,
\[
 \lim_{r\downarrow0}\frac1{2r}\int_{-r}^r
 |f_1(x-y)f_2(x+y)-f_1(x)f_2(x)|\,\dy=0.
\]
For the corresponding differentiation result without
absolute values when $p\ge1$, see~\cite[Section~5]{GFI}.
Applying Theorem~\ref{thm:M_strong_bounds} and the preceding
differentiation result along lines parallel to a fixed
direction, we obtain the following proposition.

\begin{proposition}\label{prop:app-direction}
Let $d\ge1$, let $v\in\R^d$ be a fixed unit vector and let
$f_i\in L^{p_i}(\R^d)$, $i=1,2$. Then
\[
 \left\|\sup_{r>0}\frac1{2r}\int_{-r}^r
      |f_1(\cdot-tv)f_2(\cdot+tv)|\,\dt\right\|_{L^p(\R^d)}
 \le C_{p_1,p_2}\|f_1\|_{L^{p_1}(\R^d)}\|f_2\|_{L^{p_2}(\R^d)}
\]
with the same constant as in Theorem~\ref{thm:M_strong_bounds}.
The averages without absolute values converge to $f_1f_2$ almost
everywhere as $r\downarrow0$ and in $L^p(\R^d)$ if $p<\infty$.
\end{proposition}

On $\R$, let $f_i\in L^{p_i}(\R)$ and let $K$ be measurable with $|K|$
majorized by an even integrable function $H$ which is nonincreasing
on $(0,\infty)$. For $t>0$ put
\[
 B_t^K(x):=\int_\R t^{-1}K(y/t)f_1(x-y)f_2(x+y)\,\dy.
\]
Then $\sup_{t>0}|B_t^K|\le\|H\|_1 M(f_1,f_2)$ and $B_t^K$ converges
to $(\int_\R K)f_1f_2$ almost everywhere as $t\downarrow0$ and in
$L^p(\R)$ if $p<\infty$. For $K\in\cS(\R)$ this gives a maximal
estimate for the multipliers with symbols $\widehat K(t(\xi-\eta))$.

For the heat and Poisson kernels $K_t(y)=(4\pi t)^{-1/2}e^{-y^2/(4t)}$
and $K_t(y)=t/(\pi(t^2+y^2))$, respectively, the diagonal traces
$U(t,x,x)$ of
\[
 U(t,u,v)=\int_\R K_t(y)f_1(u-y)f_2(v+y)\,\dy
\]
satisfy $\sup_{t>0}|U(t,x,x)|\le M(f_1,f_2)(x)$ and converge to
$f_1f_2$ almost everywhere and, if $p<\infty$, in $L^p(\R)$ as
$t\downarrow0$. These are the heat and Poisson extensions in the
direction $(1,-1)$.

Finally, if $f_i\in W^{1,p_i}(\R)$, then $M(f_1,f_2)$ has a locally
absolutely continuous representative satisfying
\begin{align*}
 |(M(f_1,f_2))'| &\le M(f_1',f_2)+M(f_1,f_2')\quad\text{a.e.},\\
 \|M(f_1,f_2)\|_p+\|(M(f_1,f_2))'\|_p
 &\le C_{p_1,p_2}\|f_1\|_{W^{1,p_1}}\|f_2\|_{W^{1,p_2}}.
\end{align*}
For earlier regularity results see~\cite{CM,LW}.

\section*{Acknowledgments}
The authors take responsibility for the development of the proof and its correctness and acknowledge the use of AI assistance in the preparation of this manuscript. The research of Alves was supported by KAUST under
Award No.\ ORFS-CRG12-2024-6430. The research of Grafakos was supported by the Simons Foundation under Grant No.\ SFI-MPS-TSM-00012681.

\end{document}